\documentclass[11pt,a4paper]{article}
\usepackage[margin=25mm]{geometry}
\usepackage{graphicx}
\usepackage{amsthm,amsmath,amsfonts,amssymb}
\usepackage[numbers]{natbib}
\usepackage{color}
\usepackage{bm}
\usepackage[all]{xy}
\usepackage{tikz}
\usepackage{mathrsfs}
\usepackage{stmaryrd}
\DeclareMathOperator*{\esssup}{ess\,sup}

\newtheorem{theorem}{Theorem}
\newtheorem{proposition}{Proposition}

\newtheorem{lemma}{Lemma}

\newtheorem*{claim}{Claim}

\theoremstyle{definition}
\newtheorem*{remark}{Remark}
\newtheorem{definition}{Definition}
\newtheorem{assumption}{Assumption}

\usepackage[hidelinks]{hyperref}
\hypersetup{
  pdftitle={Dynamic Programming and Hamilton--Jacobi--Bellman Equations for Stochastic Control with Jumps under Progressive Controls},
  pdfauthor={Yuanzhuo Song and Hanxiao Wang}
}
\title{Dynamic Programming and Hamilton--Jacobi--Bellman Equations for Stochastic Control with Jumps under Progressive Controls\thanks{This work is supported in part by the National Natural Science Foundation of China under Grant Nos.~12501621, 12671540, 12522121 and 1263101.}}
\author{Yuanzhuo Song\thanks{Corresponding author. School of Mathematical Sciences, Shenzhen University, Shenzhen, China (\texttt{yuanzhuo@szu.edu.cn}).}
\and Hanxiao Wang\thanks{School of Mathematical Sciences, Shenzhen University, Shenzhen, China (\texttt{hxwang@szu.edu.cn}).}}
\date{}

\begin{document}

\maketitle

\begin{abstract}
This paper establishes the dynamic programming principle for stochastic control systems driven by Brownian motion and a Poisson random measure, with progressively measurable controls. We characterize the admissible control space through two mutually singular measures associated with its continuous and jump components and establish a density result in the corresponding control metric. This allows us to prove that the value function is deterministic and to establish the dynamic programming principle. We then derive the associated Hamilton–Jacobi–Bellman equation, which involves separate optimizations for the local and nonlocal terms, with the supremum in the latter taken inside the Lévy integral. Under suitable assumptions, the value function is characterized as the unique viscosity solution in a prescribed growth class. The uniqueness proof combines the nonlocal Jensen–Ishii lemma with estimates uniform in the control variable. These results describe how allowing controls to use information revealed at jump times changes the dynamic programming equation.
\end{abstract}

\par

\par\medskip

\section{Introduction}
In traditional stochastic control problems involving jumps, controls are usually assumed to be predictable; we refer to this setting as the predictable structure. One main reason for this assumption is that stochastic integrals of predictable processes with respect to Poisson random measures share many useful properties with stochastic integrals with respect to Brownian motion. In contrast, the progressive structure refers to a class of stochastic control problems in which controls are only assumed to be progressively measurable. This structure was first introduced in \cite{songMaximumPrincipleProgressive2020} to establish a general maximum principle for stochastic control systems with jumps. Although the distinction between the predictable and progressive structures appears to concern only the measurability of the controls, it leads to substantial mathematical differences. In particular, stochastic integrals of progressively measurable processes with respect to Poisson random measures do not, in general, enjoy many of the convenient properties available in the predictable case, which gives rise to significant additional difficulties in the analysis. It is worth emphasizing that such a distinction disappears for continuous stochastic systems: in this case, the predictable and progressive structures are essentially equivalent, and no analogous difference arises.

Practically, the distinction between predictable and progressive controls is particularly relevant in financial models with jumps. In the classical continuous-time portfolio framework, trading strategies are often required to be predictable, meaning that the portfolio position is determined before the occurrence of a market shock. However, in modern financial markets, automated and event-driven trading systems may automatically adjust positions when a market variable, such as a bond yield or asset price, crosses a prescribed threshold. If the threshold is crossed by a jump at time $t$, the resulting trading decision may depend on the information revealed at $t$, rather than solely on the pre-jump information $\mathcal F_{t-}$. Such a mechanism is naturally represented by a progressive control. This feature is relevant to portfolio optimization, jump-risk management, optimal execution, and credit-risk management.

Under the progressive structure, the control is characterized by both its con\-tin\-u\-ous-time behavior and its behavior at jump times. The former is described with respect to the measure $\nu=\mathrm{Leb}\times\mathbb P$ and corresponds to the usual predictable component, while the latter is associated with the measure \(\mu\) induced by the Poisson random measure \(N\) and captures the response of the control to information revealed at jump times. Thus, in jump-driven financial models, the progressive structure can represent a genuinely different trading mechanism, rather than merely a technical enlargement of the admissible control class. For further reading, we refer to \cite{songMaximumPrincipleStochastic2023} for a stochastic maximum principle under a convex control domain, \cite{songGeneralMaximumPrinciple2022} for a general stochastic maximum principle driven by a Markov chain, and \cite{zhengGlobalMaximumPrinciple2023} for forward-backward stochastic systems.

A cornerstone of stochastic control theory is the dynamic programming principle (DPP), which provides a recursive characterization of the value function and leads naturally to the associated Hamilton–Jacobi–Bellman (HJB) equation. Since the pioneering work of Bellman \cite{bellmanTheoryDynamicProgramming1952}, the DPP has been extensively studied and developed in various stochastic control settings. For systems without control, Peng \cite{pengProbabilisticInterpretationSystems1991} studied backward stochastic differential equations (BSDEs) and established a probabilistic interpretation of viscosity solutions for a class of quasilinear parabolic partial differential equations (PDEs). For stochastic control systems driven by Brownian motion, Peng \cite{pengGeneralizedDynamicProgramming1992} established the DPP and characterized the value function as the viscosity solution of the corresponding HJB equation. For uncontrolled systems with jumps, Barles, Buckdahn, and Pardoux \cite{barlesBackwardStochasticDifferential1997} studied BSDEs with jumps and established the existence and uniqueness of viscosity solutions for a class of integro-differential PDEs. For controlled systems with jumps, Li and Peng \cite{liStochasticOptimizationTheory2009} established the DPP and derived the corresponding HJB equation under the predictable structure. Related developments include optimal stopping of controlled jump diffusions \cite{phamOptimalStopping1998}, stochastic differential games \cite{buckdahnLiGames2008}, and a weak DPP for viscosity solutions \cite{bouchardTouziWeak2011}. The classical viscosity framework is presented in \cite{crandallUsersGuide1992}, while viscosity solutions of nonlinear integro-differential equations were studied in \cite{alvarezTourinViscosity1996}. Jakobsen and Karlsen \cite{jakobsenKarlsenMaximum2006} developed a maximum principle applicable to integro-partial differential equations, and Barles and Imbert \cite{barlesSecondorderEllipticIntegrodifferential2008} established a nonlocal Jensen--Ishii lemma that provides both second-order jet information and suitable approximating test functions. We use the latter lemma in the uniqueness proof to handle the small-jump terms, together with estimates uniform in the control variable for the supremum inside the L\'evy integral. In this paper, we establish the dynamic programming principle (DPP) and derive the corresponding Hamilton–Jacobi–Bellman (HJB) equation for stochastic control systems with jumps under the progressive structure.

Due to the introduction of the measure $\mu$, the admissible control should be integrable under the measure $\nu+\mu$. This constitutes a fundamental difference from the predictable structure. In the predictable setting, the determinism of the value function can be established by exploiting the fact that
$\mathbb{U}_p^t$ (see (\ref{UPT}) for definition) forms a dense subset in $\mathcal{U}^{t,T}_p$ (see (\ref{addp}) for definition). 
However, this property no longer holds in the new admissible control set with control integrable under $\nu+\mu$.
Consequently, establishing the determinism of the value function becomes a nontrivial issue under the progressive structure. To overcome this difficulty, we first investigate the structure of the admissible control set and decompose it as the direct sum of two suitable subspaces. We then construct a new total subset of this space, which allows us to establish the determinism of the value function.

In the predictable structure, the HJB equation is an integro-differential PDE in which the supremum is taken outside the integral. In contrast, under the progressive structure, the HJB equation involves two supremum operations: one is taken over the continuous component of the control, while the other is taken over the jump component and appears inside the integral. This distinct structure requires the continuous and jump components to be treated separately in establishing the existence and uniqueness of solutions to the HJB equation, which presents an additional technical difficulty.

The main contributions of this paper can be summarized as follows. We establish the dynamic programming principle for stochastic control systems with jumps under the progressive structure and derive the corresponding HJB equation. To this end, we develop a new characterization of the underlying control space, establish the determinism of the value function, and address the distinct analytical structures arising from the continuous and jump components of the control. We further establish the existence and uniqueness of the solution to the resulting HJB equation.

The remainder of this paper is organized as follows. Section 2 introduces the stochastic control system under the progressive structure and presents the relevant assumptions and preliminaries. Section 3 investigates the mathematical properties of the admissible control set, including its decomposition into suitable subspaces and the construction of a total subset. Section 4 establishes the dynamic programming principle and the determinism of the value function. Section 5 derives the corresponding HJB equation and establishes the existence and uniqueness of its solution.

\section{Preliminaries}
Let $(\Omega,\mathcal{F},\mathbb
P)$ be a probability space. Suppose there are the following two mutually independent processes:
\begin{enumerate}
    \item a one-dimensional Brownian motion $B_t$,
    \item a Poisson random measure $N(dt,dz)$ on $[0,T]\times Z$, where $Z=\mathbb{R}^m\backslash\{0\}$ with its Borel $\sigma$-algebra $\mathcal{Z}:=\mathcal{B}(Z)$. We suppose the compensator of $N$ is $dt\times d\lambda$, where $\lambda$ is a L\'evy measure on $(Z,\mathcal{Z})$, i.e., $\int_Z 1\wedge|z|^2\lambda(dz)<\infty$. Let $\tilde{N}(A\times B):=N(A\times B)-\text{Leb}(A)\lambda(B)$ when $\text{Leb}(A)<\infty,\lambda(B)<\infty$. 
\end{enumerate}
Suppose $\{\mathcal{F}_t\}_{0\le t\le T}$ is the completion of the natural filtration generated by $B, N$, i.e.,
\begin{equation*}
    \mathcal{F}_t=\sigma(B_r,N([0,r]\times A)\mid r\le t,A\in\mathcal{Z})\vee\mathcal{N},
\end{equation*}
where $\mathcal{N}$ denotes the totality of $\mathbb{P}$-null sets. For each fixed $t\in [0,T)$, we set 
\begin{equation*}
    \mathcal{F}^t_s=\sigma(B_r-B_t,N([t,r]\times A)\mid t\le r\le s,A\in\mathcal{Z})\vee\mathcal{N},
\end{equation*}

As we know, there is a sequence of $\mathcal{F}_t$ stopping times $\{T_n\}_{n=1}^{\infty}$, and an $\mathcal{F}_t$ optional process $\beta_t$ such that for any positive measurable process $h(t,z,\omega)$, we have
\begin{equation*}
    \int_0^t\int_Zh(s,z,\omega)N(ds,dz)=\sum_{n=1}^{\infty}h(T_n,\beta_{T_n},\omega)I_{\{T_n\le t\}}.
\end{equation*}

In this paper, we  
set $\rho:Z\to \mathbb{R}_+$ a measurable function such that $0<\rho(z)\le C(1\wedge|z|)$ for some constant $C$. Since $\lambda$ is a L\'evy measure, we know $\rho$ is square integrable. 

Considering the measurable space $([0,T]\times\Omega,\mathcal{B}([0,T])\otimes\mathcal{F})$, the Brownian motion generates a measure $\nu$ on it, i.e.,
\begin{equation*}
    \nu(A)=\mathbb{E}\left[\int_0^TI_Ad[ B,B]_t\right]=\mathbb{E}\left[\int_0^TI_Adt\right]=(\text{Leb}\times\mathbb{P})(A), A\in\mathcal{B}([0,T])\otimes\mathcal{F}.
\end{equation*}
Similarly, there is a measure $\mu$ generated by $N$,
\begin{equation*}
    \mu(A)=\mathbb{E}\left[\int_0^T\int_Z\rho^2(z)I_AN(dt,dz)\right]=\mathbb{E}\left[\int_0^TI_AdN^{\rho}_t\right], A\in\mathcal{B}([0,T])\otimes\mathcal{F},
\end{equation*}
where $N_t^{\rho}:=\int_Z\rho^2(z)N([0,t]\times dz)$. Noticing that
\[
\mu\left(\left(\cup_{n=1}^{\infty}{\llbracket T_n\rrbracket}\right)^c\right)=0,
\qquad \nu\left(\cup_{n=1}^{\infty}{\llbracket T_n\rrbracket}\right)=0,
\] where $\llbracket T_n\rrbracket:=\{(t,\omega)\in[0,T]\times\Omega\mid\allowbreak T_n(\omega)=t\}$ is a stochastic interval, we know $\nu,\mu$ are singular with each other.

Given $t\in [0,T)$, let $\mathcal{G}$ (resp. $\mathcal{P}$) be the $\mathcal{F}_s$-progressive (resp. $\mathcal{F}_s$-predictable) $\sigma$-algebra on $[t,T]\times\Omega$. We shall introduce the following spaces
\begin{enumerate}
    \item 
      $S^2[t,T]:=\{X:[t,T]\times \Omega \to \mathbb{R}^n\mid\allowbreak X$ is $\mathcal{F}_s$-adapted with c\`adl\`ag paths and\linebreak $\mathbb{E}\left[\sup_{t\le r\le T}|X_r|^2\right]<\infty\}$.
      \item$C^2([0,T]\times\mathbb{R}^n):=\{\phi:[0,T]\times\mathbb{R}^n\to \mathbb{R}\mid\allowbreak \phi$ is twice continuously differentiable.\}
\end{enumerate}
 Now, we introduce the system starting from $t$ with initial value $x$,
\begin{equation}\label{system}
    \begin{aligned}
       X^{t,x,u}_s=&x+\int_t^s b(r,X^{t,x,u}_r,u_r)dr+\int_t^s\sigma(r,X^{t,x,u}_r,u_r)dB_r\\&+\int_t^s\int_Zc(r,X^{t,x,u}_{r-},u_r,z)\tilde{N}(dr,dz), s\in[t,T],
    \end{aligned}
\end{equation}
where $b,\sigma:[0,T]\times\mathbb{R}^n\times U\to \mathbb{R}^n
$, $c:[0,T]\times\mathbb{R}^n\times U\times Z\to \mathbb{R}^n$, $U\subset \mathbb{R}^k$ is a Polish space. The admissible control set is 
\begin{equation}\label{add}
    \begin{aligned}
       \mathcal{U}^{t,T}=\Big\{u:(t,T]\times\Omega\to U\mid & u \text{ is $\mathcal{G}$ measurable,}\\ &\text{and }\int_{(t,T]\times \Omega}|u_r|^2(d\nu+d\mu)<\infty\Big\}. 
    \end{aligned}
\end{equation}
$\mathcal{U}^{t,T}$ is a metric space with metric $d( u,v)^2=\int_{(t,T]\times \Omega}| u_r-v_r|^2d(\nu+\mu)$. The cost functional is 
\begin{equation}\label{cost}
  \begin{aligned}
     J(t,x,u)=&\mathbb{E}\Big[\int_t^Tf(r,X^{t,x,u}_r,u_r)dr+\int_t^T\int_Zh(r,X^{t,x,u}_{r-},u_r,z)N(dr,dz)\\&+g(X^{t,x,u}_T)|\mathcal{F}_t\Big], 
  \end{aligned}  
\end{equation}
where $f:[0,T]\times\mathbb{R}^n\times U\to \mathbb{R}, h:[0,T]\times\mathbb{R}^n\times U\times Z\to \mathbb{R}, g:\mathbb{R}^n\to \mathbb{R}$.
The problem is to find an optimal control $\bar{u}$ (depending on $(t,x)\in [0,T)\times\mathbb{R}^n$) such that 
\begin{equation}
    v(t,x):=\esssup_{u\in\mathcal{U}^{t,T}}J(t,x,u)=J(t,x,\bar{u}),
\end{equation}
where $v$ is called the value function. For $t=T,$ we set $v(T,x)=g(x)$.

Throughout this paper, we have the following assumptions
\begin{assumption}\label{ass1}
\begin{enumerate}
    \item $b,\sigma,c$ are continuous with respect to $(t,x,u)$.
    \item  $b,\sigma,c$ are uniformly Lipschitz continuous w.r.t. $(x,u)$, i.e., for any $r\in[0,T],$ $x^1,x^2\in\mathbb{R}^n,u^1,u^2\in U$,
    $$|(b,\sigma)(r,x^1,u^1)-(b,\sigma)(r,x^2,u^2)|\le C\left(|x^1-x^2|+|u^1-u^2|\right),$$
    $$|c(r,x^1,u^1,z)-c(r,x^2,u^2,z)|\le C\rho(z)(|x^1-x^2|+|u^1-u^2|),$$
    where $C$ is a constant, $\rho$ is the measurable function given before.
    \item There is a constant $C$ such that for any $r\in[0,T], u\in U,x\in\mathbb{R}^n$,
    $|b(r,0,u)|\le C$,$|\sigma(r,0,u)|\le C$,and $|c(r,x,u,z)|\le C\rho(z)$.
\end{enumerate}
\end{assumption}
\begin{assumption}\label{ass2}
    \begin{enumerate}
        \item $f,h,g$ are continuous functions,
        \item $f,h,g$ are uniformly Lipschitz continuous w.r.t. $(x,u)$, i.e., for any $r\in[0,T],$ $x^1,x^2\in\mathbb{R}^n,u^1,u^2\in U$, there is a constant $C$ such that $$|f(r,x^1,u^1)-f(r,x^2,u^2)|\le C(|x^1-x^2|+|u^1-u^2|),$$
    $$|h(r,x^1,u^1,z)-h(r,x^2,u^2,z)|\le C\rho^2(z)(|x^1-x^2|+|u^1-u^2|).$$
    $$|g(x^1)-g(x^2)|\le C|x^1-x^2|.$$
    \item There is a constant $C$ such that for any $r\in[0,T], u\in U$,
    $|f(r,0,u)|\le C$,$|h(r,0,u,z)|\le C\rho^2(z)$.\end{enumerate}
\end{assumption}
By the results in \cite{songMaximumPrincipleProgressive2020}, there is a unique solution $X^{t,x,u}\in S^2[t,T]$ under Assumption \ref{ass1}, and for each $u\in\mathcal{U}^{t,T}$, the cost functional is well-defined under Assumption \ref{ass2}. In addition, for any $u,u^1,u^2\in\mathcal{U}^{t,T}$, $x,x^1,x^2\in\mathbb{R}^n$, $t,s\in [0,T)$, we have the following estimates
\begin{equation}\label{estx}
\begin{aligned}
    &\mathbb{E}\left[\sup_{t<r\le T}\left|X^{t,x^1,u^1}_r-X^{t,x^2,u^2}_r\right|^2\mid\mathcal{F}_t\right] \\
    &\quad\le C\Bigg\{|x^1-x^2|^2
      +\mathbb{E}\left[\left(\int_t^T|u^1_r-u^2_r|dr\right)^2\mid\mathcal{F}_t\right] \\
    &\qquad+\mathbb{E}\left[\int_t^T|u^1_r-u^2_r|^2dr\mid\mathcal{F}_t\right] \\
    &\qquad+\mathbb{E}\left[\int_t^T\int_Z\rho^2(z)|u^1_r-u^2_r|^2N(dr,dz)\mid\mathcal{F}_t\right]\Bigg\},
\end{aligned}
\end{equation}
\begin{equation}\label{estxt}
    \begin{aligned}
        \mathbb{E}\left[\sup_{t<r\le s}|X^{t,x,u}_r-x|^2\mid\mathcal{F}_t\right]\le C(s-t)(1+|x|^2),
    \end{aligned}
\end{equation}
and 
\begin{equation}\label{estc}
\begin{aligned}
        &|J(t,x^1,u^1)-J(t,x^2,u^2)|^2\le  C\left(|x^1-x^2|^2+\mathbb{E}\left[\left(\int_t^T|u^1_r-u^2_r|dr\right)^2\mid\mathcal{F}_t\right]\right)\\+&C\mathbb{E}\left[\int_t^T|u^1_r-u^2_r|^2dr\mid\mathcal{F}_t\right]+C\mathbb{E}\left[\int_t^T\int_Z\rho^2(z)|u^1_r-u^2_r|^2N(dr,dz)\mid\mathcal{F}_t\right],
\end{aligned}
\end{equation}
\begin{equation}\label{estct}
    \begin{aligned}
        |\mathbb{E}[J(t,x,u)]-\mathbb{E}[J(s,x,u)]|\le C|s-t|^{1\over 2}(1+|x|).
    \end{aligned}
\end{equation}
\begin{remark}
\begin{enumerate}
    \item 
The integrand of the stochastic integral with respect to $\tilde{N}$ in system (\ref{system}) is progressive due to the presence of $u$. Its well-posedness has been studied in our previous work \cite{songMaximumPrincipleProgressive2020}. Owing to the quasi-left continuity of $\tilde{N}$, this integral retains some desirable properties typically associated with stochastic integrals driven by predictable processes. For further details, we refer the reader to \cite{songMaximumPrincipleProgressive2020}.
\item To ensure the well-posedness of system (\ref{system}), the admissible control is required to be integrable with respect to both measures $\nu$ and $\mu$, which constitutes a significant difference from the setting involving predictable controls.
\item In the cost functional, there appears an integral with respect to $N$, which is absent in the predictable setting. This distinction arises because, under the predictable structure, one has
\begin{equation*}
    \begin{aligned}
      \mathbb{E}\Bigg[\int_t^T\int_Zh(r,X^{t,x,u}_{r-}&,u_r,z)N(dr,dz)\mid\mathcal{F}_t\Bigg]\\
      &=\mathbb{E}\left[\int_t^T\int_Zh(r,X^{t,x,u}_{r-},u_r,z)\lambda(dz)dr\mid\mathcal{F}_t\right]  
    \end{aligned}
\end{equation*}
due to the predictability of $u$.
\end{enumerate}
\end{remark}
\section{Properties of $\mathcal{U}^{t,T}$}
\subsection{The decomposition of $\mathcal{U}^{t,T}$}

The set $\mathcal{U}^{t,T}$ is characterized by two mutually singular measures, $\nu$ and $\mu$. Hence, for every control $u \in \mathcal{U}^{t,T}$, we can decompose it as $u = u I_D + u I_{D^c}$, where $D = \cup_{n=1}^{\infty} \llbracket T_n \rrbracket$. Clearly, $u I_D = 0$, $\nu$-a.s., which means that $u I_D$ vanishes under the measure associated with the Brownian motion. We therefore refer to it as the jump part of $u$, denoted by $u^d$. Similarly, $u I_{D^c} = 0$, $\mu$-a.s., and we refer to it as the continuous part of $u$, denoted by $u^c$. Now we introduce the following two spaces
\begin{equation}\label{addd}
    \mathcal{U}^{t,T}_d=\left\{u:(t,T]\times\Omega\to U\mid u \text{ is $\mathcal{G}$ measurable, and }\int_{(t,T]\times \Omega}|u_r|^2d\mu<\infty\right\},
\end{equation}
\begin{equation}\label{addc}
    \mathcal{U}^{t,T}_c=\left\{u:(t,T]\times\Omega\to U\mid u \text{ is $\mathcal{G}$ measurable, and }\int_{(t,T]\times \Omega}|u_r|^2d\nu<\infty\right\}.
\end{equation}
The metric on $\mathcal{U}^{t,T}_d$ is $d( u,v)^2=\int_{(t,T]\times \Omega}|u_r-v_r|^2d\mu$, and the metric on $\mathcal{U}^{t,T}_c$ is $d( u,v)^2=\int_{(t,T]\times \Omega}|u_r-v_r|^2d\nu$.Then we have
\begin{proposition}
    
$\mathcal{U}^{t,T}$ is isometric to $\mathcal{U}^{t,T}_d\times\mathcal{U}^{t,T}_c$.
    
\end{proposition}
\begin{proof}
Let $i:\mathcal{U}^{t,T}_d\times\mathcal{U}^{t,T}_c\to\mathcal{U}^{t,T},(u^1,u^2)\to u^1I_D+u^2I_{D^c}$. For each $u\in\mathcal{U}^{t,T}$, let $u^d$ (resp. $u^c$) be its jump (resp. continuous) part. Clearly $u^d\in\mathcal{U}^{t,T}_d$ (resp. $u^c\in\mathcal{U}^{t,T}_c$), and $i(u^d,u^c)=u$. Hence $i$ is surjective. To show $i$ is an isometry, noticing that $\langle uI_D,vI_{D^c}\rangle_{\mathbb{R}^k}=0$ for any $u\in\mathcal{U}^{t,T}_d,v\in\mathcal{U}^{t,T}_c$, we have
\begin{equation*}
   \begin{aligned}
    &\int_{(t,T]\times \Omega}|i(u^1,u^2)_r-i(v^1,v^2)_r|^2d(\nu+\mu)\\
    =&\int_{(t,T]\times \Omega}|u^1_r-v^1_r|^2I_D+|u^2_r-v^2_r|^2I_{D^c}d(\nu+\mu)\\
    =&\int_{(t,T]\times \Omega}|u^1_r-v^1_r|^2d\mu+\int_{(t,T]\times\Omega}|u^2_r-v^2_r|^2d\nu.
   \end{aligned} 
\end{equation*}
Hence we obtain the result.
\end{proof}
\begin{proposition}\label{decom}
    Let $\mathscr{J}:\mathcal{U}^{t,T}\to L^2(\mathcal{F}_t)$ be a mapping.
    Then
    \begin{equation*}
        \begin{aligned}
           \esssup_{u\in\mathcal{U}^{t,T}}\mathscr{J}(u)&=\esssup_{u^1\in\mathcal{U}^{t,T}_d}\esssup_{u^2\in\mathcal{U}^{t,T}_c}\mathscr{J}(u^1I_D
           +u^2I_{D^c})\\
           &=\esssup_{u^2\in\mathcal{U}^{t,T}_c}\esssup_{u^1\in\mathcal{U}^{t,T}_d}\mathscr{J}(u^1I_D
           +u^2I_{D^c})
        \end{aligned}\end{equation*}
\end{proposition}
\begin{proof}
Let $i$ be the isometry from $\mathcal{U}^{t,T}_d\times\mathcal{U}^{t,T}_c$ to $\mathcal{U}^{t,T}$. Then
\begin{equation*}
    \begin{aligned}
    \esssup_{u\in\mathcal{U}^{t,T}}\mathscr{J}(u)&=\esssup_{(u^1,u^2)\in \mathcal{U}^{t,T}_d\times\mathcal{U}^{t,T}_c}\mathscr{J}\circ i(u^1,u^2)\\
    &=\esssup_{u^1\in\mathcal{U}^{t,T}_d}\esssup_{u^2\in\mathcal{U}^{t,T}_c}\mathscr{J}\circ i(u^1,u^2)\\
    &=\esssup_{u^1\in\mathcal{U}^{t,T}_d}\esssup_{u^2\in\mathcal{U}^{t,T}_c}\mathscr{J}(u^1I_D
           +u^2I_{D^c})
    \end{aligned}
\end{equation*}
\end{proof}
\subsection{A dense subset of $\mathcal{U}^{t,T}$}

In the dynamic programming principle under the predictable structure, the following set
\begin{equation}\label{UPT}
\begin{aligned}
&\mathbb{U}^t_p:=\Big\{u_s=\sum_{i,j,k=1}^K\alpha_{ijk}I_{A_i}I_{B_{kj}}I_{(a_k,a_{k+1}]}(s)\mid K\in\mathbb{N},\{A_i\}\text{ is an $\mathcal{F}_t$-partition of $\Omega$},\\
&\{B_{kj}\}_{j=1}^K\text{ is an $\mathcal{F}_{a_k}$-partition of $\Omega$ for each $k$},\\
&t=a_{1}\le...\le a_i\le a_{i+1}\le...\le a_{K+1}=T,\alpha_{ijk}\in U\Big\}
\end{aligned}
\end{equation}
forms a dense subset of the admissible control set \begin{equation}\label{addp} \begin{aligned} \mathcal{U}_p^{t,T}=\Big\{u:(t,T]\times\Omega\to U\mid & u \text{ is $\mathcal{P}$ measurable,}\\ &\text{and }\int_{(t,T]\times \Omega}|u_r|^2d\nu<\infty\Big\}. \end{aligned} \end{equation}
This density property plays a crucial role in establishing that the value function is deterministic. However, in our progressive setting, $\mathbb{U}^t_p$ is no longer dense in $\mathcal{U}^{t,T}$. There are two reasons for this. First, the collection ${I_{A_i}I_{B_i}I_{(a,b]}}$ does not form a $\pi$-system that generates $\mathcal{G}$. Second, in our framework, the control is additionally required to be integrable with respect to the measure $\mu$. To overcome this difficulty, we introduce two new sets
\begin{equation*}
    \begin{aligned}
    \mathbb{U}^t_0:&=\Big\{ u:[t,T]\times\Omega\to U \mid u\text{ is $\mathcal{F}^t_s$-progressive  and } u\in\mathcal{U}^{t,T}\Big\},\\
    \mathbb{U}^t:&=\left\{u=\sum_{i=1}^kI_{A_i}u^i\mid u^i\in\mathbb{U}^t_0, k\in\mathbb{N},\{A_i\}_{i=1}^k\text{ is an $\mathcal{F}_t$-partition of $\Omega$}\right\}.
    \end{aligned}
\end{equation*}
We will prove $\mathbb{U}^t$ is a dense subset of $\mathcal{U}^{t,T}$.

Now, we define $N^{\epsilon}_t:=\int_{|z|>\epsilon}\rho^2(z)N([0,t]\times dz)$, which is a process with intensity $\int_{|z|>\epsilon}\rho^2(z)\lambda(dz)<\infty$. 
Then the jump times $T^{\epsilon}_n$ of $N^{\epsilon}_t$ form an increasing sequence of stopping times tending to infinity. In addition, $D=\cup_{\epsilon>0}D^{\epsilon}$, where $D^{\epsilon}:=\cup_{n=1}^{\infty}{\llbracket T^{\epsilon}_n\rrbracket}$.
Let $\bar{N}^{\epsilon}_s:=N^{\epsilon}_s-N^{\epsilon}_t, s\ge t$. Clearly, $\bar{N}^{\epsilon}_s$ is adapted to $\mathcal{F}^t_s$. The $n$th jump time $\bar{T}^{\epsilon}_n$ of $\bar{N}^{\epsilon}$ is $\bar{T}^{\epsilon}_n=T^{\epsilon}_{\Lambda_t+n}\ge t$, where $\Lambda_t=\sum_{r\le t}I_{\{\Delta N^{\epsilon}_r\neq0\}}$ is the total number of jumps of $N^{\epsilon}$ up to time $t$. Hence $\bar{T}^{\epsilon}_n$ is an $\mathcal{F}^t_s$ stopping time as well as an $\mathcal{F}_s$ stopping time. The following lemma is to find a $\pi$-system of $\mathcal{F}_{T^{\epsilon}_{\Lambda_t+n}}$.
\begin{lemma}\label{l3}
For any $n\in\mathbb{N},t\in [0,T)$, let $\mathcal{H}_s$ be the completion of the following filtration
\begin{equation*}
\sigma(B_{r\wedge T^{\epsilon}_{\Lambda_t+n}},N([0,r\wedge T^{\epsilon}_{\Lambda_t+n}]\times A)\mid r\le s,A\in\mathcal{Z}).
\end{equation*} Then we have
$\mathcal{F}_{T^{\epsilon}_{\Lambda_t+n}}={\mathcal{H}}_{\infty}$.
\end{lemma}
\begin{proof}
Clearly, the right side is a subset of the left side. 

Conversely, noticing $T^{\epsilon}_{\Lambda_t+n}\ge t$ for each $n$, we know ${\mathcal{H}_s}=\mathcal{F}_s$ for $s\le t$. For $s\ge t$, let 
$$J_s=\sum_{r\le s}I_{\left\{\Delta N^{\epsilon}_{r\wedge T^{\epsilon}_{\Lambda_t+n}}\neq0\right\}}$$ be the process counting the jumps of $N^{\epsilon}_{r\wedge T^{\epsilon}_{\Lambda_t+n}}$. Clearly, $J$ is adapted to $\mathcal{H}$. Since $$\{T^{\epsilon}_{\Lambda_t+n}\le s\}=\{J_s=\Lambda_t+n\}\in\mathcal{H}_s,$$
Then we know $T^{\epsilon}_{\Lambda_t+n}$ is also an ${\mathcal{H}}_s$ stopping time.

For any $A\in \mathcal{F}_{T^{\epsilon}_{\Lambda_t+n}}$, by the martingale representation theorem of $(B,\tilde{N})$ with respect to $\mathcal{F}_s$, we have
\begin{equation*}
    \begin{aligned}
I_A=&P(A)+\int_0^{T^{\epsilon}_{\Lambda_t+n}}H_sI_{\{s\le T^{\epsilon}_{\Lambda_t+n}\}}dB_s+\int_0^{T^{\epsilon}_{\Lambda_t+n}}\int_Zh_s(z)I_{\{s\le T^{\epsilon}_{\Lambda_t+n}\}}\tilde{N}(ds,dz)   \\
=&P(A)+\int_0^{\infty}H_sI_{\{s\le T^{\epsilon}_{\Lambda_t+n}\}}dB^{T^{\epsilon}_{\Lambda_t+n}}_s+\int_0^{\infty}\int_Zh_s(z)I_{\{s\le T^{\epsilon}_{\Lambda_t+n}\}}\tilde{N}^{T^{\epsilon}_{\Lambda_t+n}}(ds,dz)
    \end{aligned}
\end{equation*}
where $H_s$, $h_s(z)$ are $\mathcal{F}_s$-predictable. However, the stochastic integrals are defined under the filtration $\mathcal{F}_s$. To show the integral is also under the filtration of ${\mathcal{H}}_s$, we need to first show $H_sI_{\{s\le T^{\epsilon}_{\Lambda_t+n}\}}$ is also ${\mathcal{H}}_s$-predictable. Set
\begin{equation*}
    \mathcal{M}:=\{X:[0,T]\times\Omega\to \mathbb{R}\mid XI_{\{s\le T^{\epsilon}_{\Lambda_t+n}\}} \text{ is ${\mathcal{H}}_s$-predictable.}\}
\end{equation*}
Then $1\in\mathcal{M}$ because $T^{\epsilon}_{\Lambda_t+n}$ is an ${\mathcal{H}}_s$ stopping time; if $X,Y\in\mathcal{M}$ are bounded, then for any $a,b\in\mathbb{R}$ we have $aX+bY\in\mathcal{M}$; if $X_n\in\mathcal{M}, X_n\ge 0$ and increases to $X$, then $X\in\mathcal{M}$. Thus $\mathcal{M}$ is a monotone class. Now suppose $X_s=I_CI_{(a,b]}(s)$, where $C\in\mathcal{F}_a$. Then there is a measurable function $f:\mathbb{R}^{\mathbb{N}}\to \mathbb{R}$, $t_n\le a, A_n\in\mathcal{Z}$ such that 
\begin{equation*}
    I_C=f(B_{t_1},N([0,t_1]\times A_1)...,B_{t_n},N([0,t_n]\times A_n),...)
\end{equation*}
Hence 
\begin{equation*}
    X_sI_{\{s\le T^{\epsilon}_{\Lambda_t+n}\}}=f\left(...,B^{T^{\epsilon}_{\Lambda_t+n}}_{t_n},N([0,t_n\wedge {T^{\epsilon}_{\Lambda_t+n}}]\times A_n),...\right)I_{\{s\le T^{\epsilon}_{\Lambda_t+n}\}}I_{(a,b]}(s)
\end{equation*}
is ${\mathcal{H}}_s$-predictable. Then by monotone class theorem, we know all positive $\mathcal{F}_s$-predictable processes and all bounded $\mathcal{F}_s$-predictable processes belong to $\mathcal{M}$. Hence $H=H^+-H^-$ also belongs to $\mathcal{M}$. Similarly, we can show
\[
h_s(z)I_{\{s\le T^{\epsilon}_{\Lambda_t+n}\}}
\]
is also ${\mathcal{H}}_s$-predictable. Hence the two stochastic integrals
\begin{equation*}
    \int_0^{\infty}H_sI_{\{s\le T^{\epsilon}_{\Lambda_t+n}\}}dB^{T^{\epsilon}_{\Lambda_t+n}}_s,\int_0^{\infty}\int_Zh_s(z)I_{\{s\le T^{\epsilon}_{\Lambda_t+n}\}}\tilde{N}^{T^{\epsilon}_{\Lambda_t+n}}(ds,dz)
\end{equation*}
are also well-defined under the  filtration ${\mathcal{H}}_s$, i.e., $I_A\in{\mathcal{H}}_{\infty}$.
\end{proof}
\begin{lemma}\label{l4}
\begin{equation*}
    \mathcal{F}_{T^{\epsilon}_{\Lambda_t+n}}=\mathcal{F}_t\vee\mathcal{F}^t_{T^{\epsilon}_{\Lambda_t+n}}
\end{equation*}
\end{lemma}
\begin{proof}
It is obvious that $\mathcal{F}_t\vee\mathcal{F}^t_{T^{\epsilon}_{\Lambda_t+n}}\subset\mathcal{F}_{T^{\epsilon}_{\Lambda_t+n}}$. Conversely, since $B_{s\wedge T^{\epsilon}_{\Lambda_t+n}}=B_{s\wedge T^{\epsilon}_{\Lambda_t+n}}-B_t+B_t\in \mathcal{F}_t\vee\mathcal{F}^t_{T^{\epsilon}_{\Lambda_t+n}}$, and $N([0,s\wedge T^{\epsilon}_{\Lambda_t+n}]\times A)=N([t,s\wedge T^{\epsilon}_{\Lambda_t+n}]\times A)+N([0,t)\times A)$ for $s\ge t$; $B_{s\wedge T^{\epsilon}_{\Lambda_t+n}}=B_s, N([0,s\wedge T^{\epsilon}_{\Lambda_t+n}]\times A)=N([0,s]\times A)$ for $s\le t$ , we know $\mathcal{F}_{T^{\epsilon}_{\Lambda_t+n}}\subset\mathcal{F}_t\vee\mathcal{F}^t_{T^{\epsilon}_{\Lambda_t+n}}$ by Lemma \ref{l3}.
\end{proof}
\begin{proposition}\label{dense}
$\mathbb{U}^t$ is dense in $\mathcal{U}^{t,T}$.
\end{proposition}
\begin{proof}
Without loss of generality, we assume $U=\mathbb{R}^k$. Then $\mathcal{U}^{t,T}$ is a Hilbert space. It is sufficient to show for  $K\in \mathcal{U}^{t,T}$, if 
\begin{equation}\label{da}
    \mathbb{E}\left[\int_t^T\langle K_r,u_r\rangle dr+\int_t^T\int_Z\rho^2(z) \langle K_r,u_r\rangle N(dr,dz)\right]=0
\end{equation}
for each $u\in \mathbb{U}^t$, then $K=0$. Let $u_s=\alpha I_BI_{\{T^{\epsilon}_{\Lambda_t+n}\le T\}}I_{\llbracket T^{\epsilon}_{\Lambda_t+n}\rrbracket}(s)$, where $B\in \mathcal{F}^t_{T^{\epsilon}_{\Lambda_t+n}},\alpha\in\mathbb{R}^k$. Then $u$ is $\mathcal{F}^t_s$ progressive. For any $A\in \mathcal{F}_t$, $u'=I_Au$ is a process in $\mathbb{U}^t$. Substituting $u'$ into (\ref{da}), we have
\begin{equation*}
    \begin{aligned}
        0=&\mathbb{E}\left[I_{\{T^{\epsilon}_{\Lambda_t+n}\le T\}}I_AI_B\langle K_{T^{\epsilon}_{\Lambda_t+n}},\alpha\rangle\int_Z\rho^2(z) N(\{T^{\epsilon}_{\Lambda_t+n}\},dz)\right]\\=&\mathbb{E}\left[I_{\{T^{\epsilon}_{\Lambda_t+n}\le T\}}I_AI_B\langle K_{T^{\epsilon}_{\Lambda_t+n}},\alpha\rangle\Delta N^{\rho}_{T^{\epsilon}_{\Lambda_t+n}}\right]\\=&\mathbb{E}\left[\rho^2(\beta_{T^{\epsilon}_{\Lambda_t+n}})I_{\{T^{\epsilon}_{\Lambda_t+n}\le T\}}I_AI_B\langle K_{T^{\epsilon}_{\Lambda_t+n}},\alpha\rangle\right].
    \end{aligned} 
\end{equation*}
By Lemma \ref{l4}, we know $\text{span}\{I_AI_B\mid A\in\mathcal{F}_t,B\in \mathcal{F}^t_{T^{\epsilon}_{\Lambda_t+n}}\}$ is dense in $L^2( \mathcal{F}_{T^{\epsilon}_{\Lambda_t+n}})$. Noticing $\rho>0$, we have $K_{T^{\epsilon}_{\Lambda_t+n}}I_{\{T^{\epsilon}_{\Lambda_t+n}\le T\}}=0, a.s.$ for each $n\ge 1$. Then
\begin{equation*}
  \begin{aligned}
      K_{T^{\epsilon}_n}I_{\{T^{\epsilon}_{n}\le T\}}=\sum_{k=0}^{n-1}I_{\{\Lambda_t=k\}}K_{T^{\epsilon}_{\Lambda_t+n-k}}I_{\{T^{\epsilon}_{\Lambda_t+n-k}\le T\}}+I_{\{\Lambda_t\ge n\}}K_{T^{\epsilon}_n} 
      =K_{T^{\epsilon}_n}I_{\{T^{\epsilon}_n\le t\}},
  \end{aligned}
\end{equation*}
i.e., $K_{T^{\epsilon}_n}I_{\{T\ge T^{\epsilon}_n>t\}}=0$. Hence $KI_{D^{\epsilon}}I_{(t,T]}=0$ for each $\epsilon$, i.e., $K=0, \mu$-a.s.

Next, we set $u=\alpha I_AI_BI_{(a,b]}$, where $A\in\mathcal{F}_t,B\in\mathcal{F}^t_a,\alpha\in\mathbb{R}^k$, $t\le a<b\le T$. Clearly, $u\in \mathbb{U}^t$. Since $KI_{D}=0$, we have
\begin{equation*}
    \begin{aligned}
      &\mathbb{E}\left[I_AI_B\left(\int_a^b\langle K_r,\alpha\rangle dr+\int_a^b\int_Z\rho^2(z) \langle K_r,\alpha\rangle N(dr,dz)\right)\right]\\=&\mathbb{E}\left[I_AI_B\int_a^b\langle K_r,\alpha\rangle dr\right]=0.  
    \end{aligned}
\end{equation*}
By the arbitrariness of $A,B,a,b,\alpha$, we know 
\begin{equation*}
    M_s:=\int_t^sK_rdr
\end{equation*}
is a continuous martingale with finite variation. Hence $M_s=0$ for every $s\in[t,T]$. Hence $K=0,\nu$-a.s. 
\end{proof}
\section{The Dynamic Programming Principle}
In the predictable setting, we require the time-shift property for the stochastic integral with respect to $\tilde{N}$. Specifically, for any predictable process $h(t,\omega,z)$ satisfying appropriate integrability conditions, we have
\begin{equation*}
    \int_t^{t+s}\int_Z h(r,\omega,z)\tilde{N}(dr,dz)=\int_0^s\int_Zh(r+t,\omega,z)\tilde{N}^t(dr,dz),
\end{equation*}
where $\tilde{N}^t(A\times B)=\tilde{N}((A+t)\times B)$. This property holds naturally in the predictable framework, since the stochastic integral can be interpreted as a Lebesgue–Stieltjes integral when $h$ is predictable. However, for stochastic integrals involving progressively measurable processes, the result is no longer immediate. For completeness, we provide a detailed proof in the Appendix. See Lemma \ref{tsp}.

\begin{proposition}\label{det4}
    v(t,x) is a deterministic function.
\end{proposition}
\begin{proof}
\textbf{Step 1.} We first show $\esssup_{u\in\mathbb{U}^t}J(t,x,u)=\esssup_{u\in\mathcal{U}^{t,T}}J(t,x,u)$.  It is obvious that $\esssup_{u\in\mathbb{U}^t}J(t,x,u)\le\esssup_{u\in\mathcal{U}^{t,T}}J(t,x,u)$. Conversely, for any $u\in\mathcal{U}^{t,T}$, there is a sequence $u^n\in\mathbb{U}^t$ such that $u^n$ converges to $u$ in $\mathcal{U}^{t,T}$ by Proposition \ref{dense}. By the continuity of $J$, we have
    $J(t,x,u^n)\to J(t,x,u)$ in $L^2(\mathcal{F}_t)$. Then there is a subsequence $J(t,x,u^{n_k})\to J(t,x,u)$ a.s. Therefore, we have $\esssup_{u\in\mathcal{U}^{t,T}}J(t,x,u)\le\esssup_{u\in\mathbb{U}^t}J(t,x,u)$.
    
\textbf{Step 2.} Next, we show $\esssup_{u\in\mathbb{U}^{t}}J(t,x,u)=\esssup_{u\in\mathbb{U}^t_0}J(t,x,u)$. It is obvious that $\esssup_{u\in\mathbb{U}^t}J(t,x,u)\ge\esssup_{u\in\mathbb{U}^t_0}J(t,x,u)$. Conversely, 
    let $u=\sum_{i=1}^k I_{A_i}u^i\in\mathbb{U}^t$, where $\{A_i\}_{i=1}^k$ is an $\mathcal{F}_t$-partition of $\Omega$. We can verify that $X^{t,x,u}_s=\sum_{i=1}^k I_{A_i}X^{t,x,u^i}_s,t\le s\le T$, and $J(t,x,u)=\sum_{i=1}^kI_{A_i}J(t,x,u^i)$. Hence
    \begin{equation*}
        J(t,x,u)\le \sum_{i=1}^kI_{A_i}\esssup_{u^i\in\mathbb{U}^t_0}J(t,x,u^i)=\esssup_{u\in\mathbb{U}^t_0}J(t,x,u).
    \end{equation*}

    \textbf{Step 3.} By Lemma \ref{det}, we know for each $u\in\mathbb{U}^t_0$, $J(t,x,u)$ is $\mathcal{F}^t_T$ measurable. Noticing $\mathcal{F}_t$ is independent of $\mathcal{F}^t_T$, we know $J(t,x,u)$ is a constant. Hence
    \begin{equation*}
v(t,x)=\esssup_{u\in\mathcal{U}^{t,T}}J(t,x,u)=\sup_{u\in\mathbb{U}^t_0} J(t,x,u)
    \end{equation*}
    is deterministic. 
\end{proof}
\begin{remark}
    By Proposition \ref{det4},since $J(t,x,u)$ is deterministic when $u\in\mathbb{U}^t_0$, we know
    \begin{equation*}
        v(t,x)=\sup_{u\in\mathbb{U}^t_0} \mathbb{E}[J(t,x,u)]\le \sup_{u\in\mathcal{U}^{t,T}} \mathbb{E}[J(t,x,u)]\le\mathbb{E}[\esssup_{u\in\mathcal{U}^{t,T}}J(t,x,u)]=v(t,x).
    \end{equation*}
Hence 
\begin{equation}\label{esstosup}
v(t,x)=\sup_{u\in\mathcal{U}^{t,T}} \mathbb{E}[J(t,x,u)]. 
\end{equation}
\end{remark}
The following property is an immediate consequence of (\ref{estc}), (\ref{estct}) and (\ref{esstosup}).
\begin{lemma}\label{Lipv}
There is a constant $C$ such that for any $x^1,x^2,x\in\mathbb{R}^n, t,s\in [0,T)$,
    \begin{equation}\label{estofv}
    \begin{aligned}
         |v(t,x^1)-v(t,x^2)| &\le C|x^1-x^2|, \\
           |v(t,x)-v(s,x)|&\le C|t-s|^{1\over 2}(1+|x|).
    \end{aligned}
    \end{equation}
\end{lemma}
By (\ref{estofv}), we know $v$ is continuous on $[0,T)\times\mathbb{R}^n$. To show it is also continuous at $T$, we first notice that for any $t\in [0,T)$ 
\begin{equation*}
    |\mathbb{E}[J(t,x,u)]-g(x)|\le C(T-t)^{1\over 2}(1+|x|^2),
\end{equation*}
then take the supremum over both sides to obtain the results.

For any $\xi\in L^2(\mathcal{F}_t),u\in\mathcal{U}^{t,T}$, let $\mathcal{X}^{t,\xi,u}_s$ be the trajectory of (\ref{system}) when the initial value is $\xi$, and the control is $u$. Similarly, we set
\begin{equation}
  \begin{aligned}
     \mathcal{J}(t,\xi,u)=&\mathbb{E}\Big[\int_t^Tf(r,\mathcal{X}^{t,\xi,u}_r,u_r)dr+\int_t^T\int_Zh(r,\mathcal{X}^{t,\xi,u}_{r-},u_r,z)N(dr,dz)\\&+g(\mathcal{X}^{t,\xi,u}_T)|\mathcal{F}_t\Big].
  \end{aligned}  
\end{equation}
Similar to the problem of predictable structure, we have the following results by the Lipschitz property of $v$ and the estimation (\ref{estx}) and (\ref{estc}) 
\begin{lemma}
    Under Assumption \ref{ass1} and Assumption \ref{ass2}, for any $\xi\in L^2(\mathcal{F}_t)$, we have
    \begin{equation*}
        v(t,\xi)=\esssup_{u\in\mathcal{U}^{t,T}}\mathcal{J}(t,\xi,u).
    \end{equation*}
\end{lemma}
\begin{proof}
    First, suppose $\xi=\sum_{i=1}^Kx_iI_{A_i}$ is a simple function, where $x_i\in\mathbb{R}^n$, $\{A_i\}$ is an $\mathcal{F}_t$ partition of $\Omega$. Similar to the case of predictable structure, we have
    \begin{equation*}
        \mathcal{J}(t,\xi,u)=\sum_{i=1}^KJ(t,x_i,u)I_{A_i}.
    \end{equation*}
    Since $A_i$ is a partition, by Lemma \ref{dir} we know
    \begin{equation*}
    \begin{aligned}
       \esssup_{u\in\mathcal{U}^{t,T}}\mathcal{J}(t,\xi,u)=&\sum_{i=1}^KI_{A_i}\esssup_{u\in\mathcal{U}^{t,T}}J(t,x_i,u) \\
       =&\sum_{i=1}^KI_{A_i}v(t,x_i)=v(t,\xi).
    \end{aligned}
    \end{equation*}
For any $\xi\in L^2(\mathcal{F}_t)$, there exist simple random variables $\xi_n$ such that $\xi_n\to\xi$ in $L^2(\mathcal{F}_t)$. By the Lipschitz property of $v$, we know $v(t,\xi_n)\to v(t,\xi)$ in $L^2(\mathcal{F}_t)$. Noticing
\begin{equation*}
\begin{aligned}
 &\left|\esssup_{u\in\mathcal{U}^{t,T}}\mathcal{J}(t,\xi_n,u)
       -\esssup_{u\in\mathcal{U}^{t,T}}\mathcal{J}(t,\xi,u)\right| \\
 &\quad\le\esssup_{u\in\mathcal{U}^{t,T}}
       |\mathcal{J}(t,\xi_n,u)-\mathcal{J}(t,\xi,u)|
       \le C|\xi_n-\xi|,
\end{aligned}
\end{equation*}
we know $\esssup_{u\in\mathcal{U}^{t,T}}\mathcal{J}(t,\xi_n,u)\to\esssup_{u\in\mathcal{U}^{t,T}}\mathcal{J}(t,\xi,u)$ in $L^2(\mathcal{F}_t)$. Hence we obtain the results.
\end{proof}
Now, we give the following Dynamic Programming Principle:
\begin{theorem}\label{dpp}
Under Assumption \ref{ass1} and Assumption \ref{ass2}, we have for any $t\in [0,T)$, $\delta>0$ with $t+\delta\le T$, $x\in\mathbb{R}^n$,
\begin{equation*}
    \begin{aligned}
        v(t,x)={}&\esssup_{u\in\mathcal{U}^{t,t+\delta}}\mathbb{E}\Bigg[
        \int_t^{t+\delta}f(r,X^{t,x,u}_r,u_r)dr \\
        &\quad+\int_t^{t+\delta}\int_Zh(r,X^{t,x,u}_{r-},u_r,z)N(dr,dz) \\
        &\quad+v(t+\delta,X^{t,x,u}_{t+\delta})\mid\mathcal{F}_t\Bigg].
    \end{aligned}
\end{equation*}
\end{theorem}
\begin{proof}
First, we notice that for any $u\in\mathcal{U}^{t,T}$, we can split it in the middle time $t+\delta$, $u^1:(t,t+\delta]\to U,u^2:(t+\delta,T]\to U$. Hence $\mathcal{U}^{t,T}=\mathcal{U}^{t,t+\delta}\times \mathcal{U}^{t+\delta,T}$. Let $u=(u^1,u^2)$ be the decomposition. Next, by the uniqueness of the solution of (\ref{system}), we know $X^{t,x,u}_s=\mathcal{X}^{t+\delta,X^{t,x,u^1}_{t+\delta},u^2}_s$ for any $u\in\mathcal{U}^{t,T},s\ge t+\delta$. Then we have
\begin{align*}
        v(t,x)={}&\esssup_{u^1\in\mathcal{U}^{t,t+\delta}}
        \esssup_{u^2\in\mathcal{U}^{t+\delta,T}}\mathbb{E}\Bigg[
        \int_t^{t+\delta}f(r,X^{t,x,u}_r,u_r)dr \\
        &\quad+\int_t^{t+\delta}\int_Zh(r,X^{t,x,u}_{r-},u_r,z)N(dr,dz) \\
        &\quad+\int_{t+\delta}^Tf\left(r,\mathcal{X}^{t+\delta,X^{t,x,u^1}_{t+\delta},u^2}_r,u_r\right)dr \\
        &\quad+\int_{t+\delta}^T\int_Zh\left(r,\mathcal{X}^{t+\delta,X^{t,x,u^1}_{t+\delta},u^2}_{r-},u_r,z\right)N(dr,dz) \\
        &\quad+g\left(\mathcal{X}^{t+\delta,X^{t,x,u^1}_{t+\delta},u^2}_T\right)\mid\mathcal{F}_t\Bigg]\displaybreak[1] \\
        ={}&\esssup_{u^1\in\mathcal{U}^{t,t+\delta}}\mathbb{E}\Bigg[
        \int_t^{t+\delta}f(r,X^{t,x,u^1}_r,u^1_r)dr \\
        &\quad+\int_t^{t+\delta}\int_Zh(r,X^{t,x,u^1}_{r-},u^1_r,z)N(dr,dz) \\
        &\quad+\esssup_{u^2\in\mathcal{U}^{t+\delta,T}}\mathbb{E}\Bigg[
        \int_{t+\delta}^Tf\left(r,\mathcal{X}^{t+\delta,X^{t,x,u^1}_{t+\delta},u^2}_r,u^2_r\right)dr \\
        &\qquad+\int_{t+\delta}^T\int_Zh\left(r,\mathcal{X}^{t+\delta,X^{t,x,u^1}_{t+\delta},u^2}_{r-},u^2_r,z\right)N(dr,dz) \\
        &\qquad+g\left(\mathcal{X}^{t+\delta,X^{t,x,u^1}_{t+\delta},u^2}_T\right)\mid\mathcal{F}_{t+\delta}\Bigg]\mid\mathcal{F}_t\Bigg]\displaybreak[1] \\
        ={}&\esssup_{u^1\in\mathcal{U}^{t,t+\delta}}\mathbb{E}\Bigg[
        \int_t^{t+\delta}f(r,X^{t,x,u^1}_r,u^1_r)dr \\
        &\quad+\int_t^{t+\delta}\int_Zh(r,X^{t,x,u^1}_{r-},u^1_r,z)N(dr,dz) \\
        &\quad+v(t+\delta,X^{t,x,u^1}_{t+\delta})\mid\mathcal{F}_t\Bigg],
\end{align*}
where the interchange of the conditional expectation and the essential supremum is justified by Lemma \ref{dir}  and the integrability estimates above.
\end{proof}
\section{Hamilton--Jacobi--Bellman equation}
In this section, we assume $U$ is a compact set, and $b,\sigma$ are Lipschitz continuous with respect to $t$, $c,h$ are Lipschitz continuous with respect to $t$ with Lipschitz constant $C\rho(z)$. 
For functions of $(t,x)$, $D$ and $D^2$ denote the spatial gradient and Hessian, respectively. Derivatives with respect to the full space-time variables are indicated explicitly by subscripts.
We consider the following partial differential equation
\begin{equation}\label{hjb}
\left\{
\begin{aligned}
       -\frac{\partial V}{\partial t}&= H(t,x,DV,D^2V)+GV(t,x),\\
       V(T,x)&=g(x).
\end{aligned}
\right.
\end{equation}
Here $H:[0,T]\times\mathbb{R}^n\times\mathbb{R}^n\times\mathbb{R}^{n\times n}\to \mathbb{R}$ is given by
\begin{equation}
\begin{aligned}
  H(t,x,p,X)=\sup_{u\in U}H_0(t,x,p,X,u),
\end{aligned}
\end{equation}
where 
\begin{equation*}
    H_0(t,x,p,X,u)=f(t,x,u)+\langle p,b(t,x,u)\rangle+{\frac{1}{2}}\text{Tr}(\sigma\sigma^{\top}(t,x,u)X).
\end{equation*}
$G$ is the nonlocal operator defined by
\begin{equation}
\begin{aligned}
   GV(t,x)=&\int_Z\sup_{u\in U}G_0(V,V)(t,x,u,z)\lambda(dz).
\end{aligned}
\end{equation}
where
\begin{equation*}
\begin{aligned}
        G_0(V^1,V^2)(t,x,u,z)=&h(t,x,u,z)+V^1(t,x+c(t,x,u,z))-V^1(t,x)\\
        &-\langle DV^2(t,x),c(t,x,u,z)\rangle.
\end{aligned}
\end{equation*}
The functions $f,b,\sigma,c,h,g$ are supposed to satisfy Assumption \ref{ass1} and Assumption \ref{ass2} in this section. Since $U$ is compact, we know $H, GV$ are continuous with respect to $t$.

First, we introduce the notion of viscosity solution
\begin{definition}\label{def1}
A continuous function $V(t,x)$ is called a viscosity subsolution (resp. supersolution)  of (\ref{hjb}) if 
\begin{enumerate}
    \item[(1)] $V(T,x)\le  g(x),x\in\mathbb{R}^n  (\text{ resp. }  \ge)$.
    \item[(2)] For any $\phi\in C^2([0,T]\times\mathbb{R}^n)$ such that $V-\phi$ attains a global maximum (resp. minimum) at some point $(t_0,x_0)\in [0,T)\times\mathbb{R}^n$, any $\delta>0$, we have
\begin{equation*}
\begin{aligned}
 &\frac{\partial\phi}{\partial t}(t_0,x_0)
   +H(t_0,x_0,D\phi(t_0,x_0),D^2\phi(t_0,x_0)) \\
 &\qquad+G^{\delta}(V,\phi)(t_0,x_0)\ge 0
   \quad(\text{resp. }\le 0),
\end{aligned}
\end{equation*}
where
\begin{equation*}
   \begin{aligned}
   G^{\delta}(V,\phi)(t,x)=&\int_{Z_{\delta}}\sup_{u\in U}G_0(\phi,\phi)(t,x,u,z)\lambda(dz)\\
   &+\int_{Z\backslash Z_{\delta}}\sup_{u\in U}G_0(V,\phi)(t,x,u,z)\lambda(dz),
\end{aligned}
\end{equation*}
 and $Z_{\delta}=\{z\in Z\mid |z|<\delta\}$.
\end{enumerate}
A continuous function $V(t,x)$ is called a viscosity solution if it is both a viscosity subsolution and a viscosity supersolution.
\end{definition}
Similar to the results in \cite{liStochasticOptimizationTheory2009}, we have
\begin{lemma}\label{l5}
    In the definition of $V$ being a viscosity subsolution (resp. supersolution), we can replace $G^{\delta}(V,\phi)(t_0,x_0)$ by $G\phi(t_0,x_0)$.
\end{lemma}
\begin{proof}
We treat only the subsolution case. Suppose $V$ is a viscosity subsolution in Definition \ref{def1}. For any $\phi\in C^2([0,T]\times\mathbb{R}^n)$ such that $V-\phi$ attains a global maximum at $(t_0,x_0)$, then for any $(t,x)\in[0,T]\times\mathbb{R}^n$,
\begin{equation*}
    V(t,x)-\phi(t,x)\le V(t_0,x_0)-\phi(t_0,x_0).
\end{equation*}
Therefore for any $x\in\mathbb{R}^n$,
\begin{equation*}
    V(t_0,x)-V(t_0,x_0)\le\phi(t_0,x)-\phi(t_0,x_0).
\end{equation*}
We have
\[
G_0(V,\phi)(t_0,x_0,u,z)\le G_0(\phi,\phi)(t_0,x_0,u,z).
\] 
Hence $G^{\delta}(V,\phi)(t_0,x_0)\le G\phi(t_0,x_0)$.

Conversely, suppose $V$ is a viscosity subsolution w.r.t. the new definition. Let $\phi\in C^2([0,T]\times\mathbb{R}^n)$. By changing $\phi(t,x)$ into $\phi(t,x)-\phi(t_0,x_0)+V(t_0,x_0)$, we can assume $\phi(t_0,x_0)=V(t_0,x_0)$. Hence $V\le \phi$. Moreover, we may assume w.l.o.g. that, for any $\alpha>0$, there is some $\eta_{\alpha}>0,\eta_{\alpha}\to 0$ as $\alpha\to 0$, such that
\begin{equation*}
    \phi(t,x)-V(t,x)\ge \eta_{\alpha}, |(t,x)-(t_0,x_0)|>\alpha.
\end{equation*}
Similar to Lemma 4.1 of \cite{liStochasticOptimizationTheory2009}, we know there exists a sequence $\phi_{\alpha}\in C^2([0,T]\times\mathbb{R}^n)$ such that
\begin{enumerate}
    \item $\phi_{\alpha}(t,x)=\phi(t,x)$, if $|(t,x)-(t_0,x_0)|\notin (\alpha,\frac{1}{\alpha}).$
    \item $\phi_{\alpha}(t,x)\ge V(t,x)$ if $\alpha<|(t,x)-(t_0,x_0)|<\frac{1}{\alpha}.$
    \item $\phi_{\alpha}(t,x)\le V(t,x)+\eta_{\alpha}$, if $3\alpha<|(t,x)-(t_0,x_0)|<\frac{1}{\alpha}-2\alpha.$
    \item $\phi_{\alpha}(t,x)\le \phi(t,x), (t,x)\in[0,T]\times\mathbb{R}^n$.
    \item There exists $\xi_{\alpha}\to 0$ as $\alpha\to 0$ such that $0\le \phi_{\alpha}(t,x)-V(t,x)\le \xi_{\alpha}$ for $|(t,x)-(t_0,x_0)|<\frac{1}{\alpha}-2\alpha.$
\end{enumerate}
Since $V(t,x)-\phi_{\alpha}(t,x)$ also attains maximum at $(t_0,x_0)$, noticing $ \frac{\partial\phi_{\alpha}}{\partial t}(t_0,x_0)= \frac{\partial\phi}{\partial t}(t_0,x_0),\allowbreak D\phi_{\alpha}(t_0,x_0)=D\phi(t_0,x_0),\allowbreak D^2\phi_{\alpha}(t_0,x_0)=D^2\phi(t_0,x_0)$, we have
\begin{equation*}
    \frac{\partial\phi}{\partial t}(t_0,x_0)+H(t_0,x_0,D\phi(t_0,x_0),D^2\phi(t_0,x_0))+G\phi_{\alpha}(t_0,x_0)\ge 0.
\end{equation*}
Then for each $\delta>0$, since $\phi_{\alpha}\le \phi$,
\begin{equation*}
    G\phi_{\alpha}(t_0,x_0)=G^{\delta}(\phi_{\alpha},\phi_{\alpha})(t_0,x_0)\le G^{\delta}(\phi_{\alpha},\phi)(t_0,x_0).
\end{equation*}
By the fifth property that $\phi_{\alpha}$ satisfies, noticing by Assumption \ref{ass1}
\begin{equation*}
|c(t_0,x_0,u,z)|\le C\rho(z)\le C,    
\end{equation*}
when $\alpha$ is sufficiently small , we have
\begin{equation*}
    \begin{aligned}
     &\left|G^{\delta}(\phi_{\alpha},\phi)(t_0,x_0)-G^{\delta}(V,\phi)(t_0,x_0)\right|\\ \le&\int_{Z\backslash Z_{\delta}}\sup_{u\in U}\left|\phi_{\alpha}(t_0,x_0+c(t_0,x_0,u,z))-V(t_0,x_0+c(t_0,x_0,u,z))\right|\lambda(dz)\\
     \le& \xi_{\alpha}\lambda(Z\backslash Z_{\delta}).
    \end{aligned}
\end{equation*}
Hence $G^{\delta}(\phi_{\alpha},\phi)(t_0,x_0)\to G^{\delta}(V,\phi)(t_0,x_0)$ as $\alpha\to 0$. Then
\begin{equation*}
    \begin{aligned}
        &\frac{\partial\phi}{\partial t}(t_0,x_0)+H(t_0,x_0,D\phi(t_0,x_0),D^2\phi(t_0,x_0))+G^{\delta}(V,\phi)(t_0,x_0)\\
        =&\lim_{\alpha\to 0}\frac{\partial\phi}{\partial t}(t_0,x_0)+H(t_0,x_0,D\phi(t_0,x_0),D^2\phi(t_0,x_0))+G^{\delta}(\phi_{\alpha},\phi)(t_0,x_0)\\
        \ge &\limsup_{\alpha\to 0}\frac{\partial\phi}{\partial t}(t_0,x_0)+H(t_0,x_0,D\phi(t_0,x_0),D^2\phi(t_0,x_0))+G\phi_{\alpha}(t_0,x_0)\ge 0.
    \end{aligned}
\end{equation*}
\end{proof}
Let $J^+V(t,x)$ (resp. $J^-V(t,x)$) be the superjets (resp. subjets) of $V$ at $(t,x)$, then we have
\begin{lemma}\label{l6.6}
    A continuous function $V(t,x)$ is a viscosity subsolution (resp. supersolution) if and only if $V(T,x)\le g(x)$ (resp. $V(T,x)\ge g(x)$), and for any $\phi\in C^2([0,T]\times\mathbb{R}^n)$ such that $V-\phi$ attains a global maximum (resp. minimum) at some point $(t_0,x_0)\in [0,T)\times \mathbb{R}^n$, any $\delta>0$, we have
    \begin{equation*}
    \frac{\partial\phi}{\partial t}(t_0,x_0)+H(t_0,x_0,D\phi(t_0,x_0),X)+G^{\delta}(V,\phi)(t_0,x_0)\ge 0, (\text{resp. }\le 0),
\end{equation*}
where $X$ denotes the spatial block of $\mathbb{X}$, and
\[
\begin{aligned}
 &(D_{(t,x)}\phi(t_0,x_0),\mathbb{X})\in J^+V(t_0,x_0),
 &&\mathbb{X}\le D^2_{(t,x)}\phi(t_0,x_0) \\
 &\bigl(\text{resp. }(D_{(t,x)}\phi(t_0,x_0),\mathbb{X})\in J^-V(t_0,x_0),
 &&\mathbb{X}\ge D^2_{(t,x)}\phi(t_0,x_0)\bigr).
\end{aligned}
\]
\end{lemma}
\begin{proof}
Sufficiency is obvious.

Necessity. We only deal with the subsolution case. Without loss of generality, we assume $\phi(t_0,x_0)=V(t_0,x_0)$. First by letting $\tilde{\phi}=\phi+\chi$, where $\chi$ is smooth, positive with compact support such that $D_{(t,x)}\chi(t_0,x_0)=0,D^2_{(t,x)}\chi(t_0,x_0)=\gamma I$ with $\gamma>0$. Then $V-\tilde{\phi}$ also attains a global maximum at $(t_0,x_0)$ with $\mathbb{X}\le D^2_{(t,x)}\tilde{\phi}(t_0,x_0)-\gamma I$. Hence without loss of generality, we can assume $\mathbb{X}\le D^2_{(t,x)}\phi(t_0,x_0)-\gamma I$. Let $p=D_{(t,x)}\phi(t_0,x_0)$. Since $(p,\mathbb{X})\in J^+V(t_0,x_0)$, there is a function $\zeta\in C^2([0,T]\times\mathbb{R}^n)$ such that $\zeta(t_0,x_0)=V(t_0,x_0),D_{(t,x)}\zeta(t_0,x_0)=p,D^2_{(t,x)}\zeta(t_0,x_0)=\mathbb{X}$ and $\zeta\ge V$. Under these conditions, there is a neighborhood $O$ of $(t_0,x_0)$ such that $\zeta\le \phi, (t,x)\in O$. Let $0\le \eta\le 1$ be a smooth function with support in $O$, and $\eta=1$ near $(t_0,x_0)$. We set $w=\eta\zeta+(1-\eta)\phi$. Then $w\in C^2([0,T]\times\mathbb{R}^n)$ and $V-w$ attains a global maximum at $(t_0,x_0)$. By Definition \ref{def1}, we know
\begin{equation*}
    \frac{\partial\phi}{\partial t}(t_0,x_0)+H(t_0,x_0,D\phi(t_0,x_0),X)+G^{\delta}(V,w)(t_0,x_0)\ge 0.
\end{equation*}
For the first term of $G^{\delta}(V,w)(t_0,x_0)$, since $w\le \phi$, we have
\begin{equation*}
    \begin{aligned}
        &\int_{Z_{\delta}}\sup_{u\in U}\Big(h(t_0,x_0,u,z)+w(t_0,x_0+c(t_0,x_0,u,z))-w(t_0,x_0)
        \\-&\langle Dw(t_0,x_0),c(t_0,x_0,u,z)\rangle\Big)\lambda(dz)\\
        &\le \int_{Z_{\delta}}\sup_{u\in U}\Big(h(t_0,x_0,u,z)+\phi(t_0,x_0+c(t_0,x_0,u,z))-\phi(t_0,x_0)
        \\-&\langle D\phi(t_0,x_0),c(t_0,x_0,u,z)\rangle\Big)\lambda(dz).
    \end{aligned}
\end{equation*}
For the second term, it is easy to verify that 
\begin{equation*}
    \sup_{u\in U}G_0(V,\phi)(t_0,x_0,u,z)=\sup_{u\in U}G_0(V,w)(t_0,x_0,u,z).
\end{equation*}
Hence we obtain the result.
\end{proof}

\begin{theorem}
    Under Assumption \ref{ass1} and Assumption \ref{ass2}, the value function $v(t,x)$ is a viscosity solution of (\ref{hjb}).
\end{theorem}
\begin{proof}
Clearly, when $t=T$, $v(T,x)=g(x)$ satisfies the boundary condition. We first show that it is a viscosity subsolution of (\ref{hjb}). 

Let $\phi\in C^2([0,T]\times\mathbb{R}^n)$ such that $\phi\ge v$ and $\phi(t_0,x_0)=v(t_0,x_0)$ for some $(t_0,x_0)\in [0,T)\times\mathbb{R}^n$. Since $v$ has linear growth w.r.t. $x$, we can without loss of generality assume that the first and second derivatives of $\phi$ are bounded. Choose $\delta$ small enough such that $t_0+\delta<T$, by Theorem \ref{dpp} we have
\begin{equation*}
    \begin{aligned}
        \phi(t_0,x_0)\le{}&\esssup_{u\in\mathcal{U}^{t_0,t_0+\delta}}\mathbb{E}\Bigg[
        \int_{t_0}^{t_0+\delta}f(r,X^{t_0,x_0,u}_r,u_r)dr \\
        &\quad+\int_{t_0}^{t_0+\delta}\int_Zh(r,X^{t_0,x_0,u}_{r-},u_r,z)N(dr,dz) \\
        &\quad+\phi(t_0+\delta,X^{t_0,x_0,u}_{t_0+\delta})\mid\mathcal{F}_{t_0}\Bigg].
    \end{aligned}
\end{equation*}
Applying It\^o's formula to $\phi(t_0+\delta,X^{t_0,x_0,u}_s)$, we have
\begin{equation*}
    \begin{aligned}
        &\phi(t_0+\delta,X^{t_0,x_0,u}_{t_0+\delta}) \\
        &\quad=\phi(t_0+\delta,x_0)
        +\int_{t_0}^{t_0+\delta}\langle D\phi(t_0+\delta,X^{t_0,x_0,u}_r),b(r,X^{t_0,x_0,u}_r,u_r)\rangle dr \\
        &\qquad+\int_{t_0}^{t_0+\delta}\langle D\phi(t_0+\delta,X^{t_0,x_0,u}_r),\sigma(r,X^{t_0,x_0,u}_r,u_r)\rangle dB_r \\
        &\qquad+\int_{t_0}^{t_0+\delta}\int_Z\langle D\phi(t_0+\delta,X^{t_0,x_0,u}_{r-}),c(r,X^{t_0,x_0,u}_{r-},u_r,z)\rangle\tilde{N}(dr,dz) \\
        &\qquad+\frac12\int_{t_0}^{t_0+\delta}\text{Tr}\left(D^2\phi(t_0+\delta,X^{t_0,x_0,u}_r)\sigma\sigma^\top(r,X^{t_0,x_0,u}_r,u_r)\right)dr \\
        &\qquad+\int_{t_0}^{t_0+\delta}\int_Z\Bigl[\phi(t_0+\delta,X^{t_0,x_0,u}_{r-}+c(r,X^{t_0,x_0,u}_{r-},u_r,z)) \\
        &\qquad\qquad-\phi(t_0+\delta,X^{t_0,x_0,u}_{r-}) \\
        &\qquad\qquad-\langle D\phi(t_0+\delta,X^{t_0,x_0,u}_{r-}),c(r,X^{t_0,x_0,u}_{r-},u_r,z)\rangle\Bigr]N(dr,dz).
    \end{aligned}
\end{equation*}
By the estimation (\ref{estxt}), we know
\begin{equation*}
    \begin{aligned}
        &\mathbb{E}\Bigg[\Bigg|\int_{t_0}^{t_0+\delta}\Bigl[
        \langle D\phi(t_0+\delta,X^{t_0,x_0,u}_r),b(r,X^{t_0,x_0,u}_r,u_r)\rangle \\
        &\qquad\qquad-\langle D\phi(r,x_0),b(r,x_0,u_r)\rangle\Bigr]dr\Bigg|\mid\mathcal{F}_{t_0}\Bigg] \\
        &\quad=\mathbb{E}\Bigg[\Bigg|\int_{t_0}^{t_0+\delta}\Bigl[
        \langle D\phi(t_0+\delta,X^{t_0,x_0,u}_r),b(r,X^{t_0,x_0,u}_r,u_r)-b(r,x_0,u_r)\rangle \\
        &\qquad\qquad+\langle D\phi(t_0+\delta,X^{t_0,x_0,u}_r)-D\phi(r,x_0),b(r,x_0,u_r)\rangle\Bigr]dr\Bigg|\mid\mathcal{F}_{t_0}\Bigg] \\
        &\quad\le C\delta\mathbb{E}\left[\sup_{t_0<r\le t_0+\delta}|X^{t_0,x_0,u}_r-x_0|^2\mid\mathcal{F}_{t_0}\right]^{1/2}=o(\delta),
    \end{aligned}
\end{equation*}
where $C$ is a constant independent of $u$. Similarly, we can know that
\begin{equation*}
    \mathbb{E}\left[\int_{t_0}^{t_0+\delta}\left|f(r,X^{t_0,x_0,u}_r,u_r)-f(r,x_0,u_r)\right|dr\right]=o(\delta),
\end{equation*}
\begin{equation*}
\begin{aligned}
 &\mathbb{E}\Bigg[\int_{t_0}^{t_0+\delta}\Bigl|
 \text{Tr}\left(D^2\phi(t_0+\delta,X^{t_0,x_0,u}_r)\sigma\sigma^\top(r,X^{t_0,x_0,u}_r,u_r)\right) \\
 &\qquad-\text{Tr}\left(D^2\phi(r,x_0)\sigma\sigma^\top(r,x_0,u_r)\right)
 \Bigr|dr\mid\mathcal{F}_{t_0}\Bigg]=o(\delta).
\end{aligned}
\end{equation*}
For the integral w.r.t. $N(dt,dz)$, since for any $x\in\mathbb{R}^n$
\begin{equation*}
    \begin{aligned}
        &\phi(t_0+\delta,x+c(r,x,u_r,z))-\phi(t_0+\delta,x)-\langle D\phi(t_0+\delta,x),c(r,x,u_r,z)\rangle\\=&\int_0^1 (1-\theta)\text{Tr}(D^2\phi(t_0+\delta,x+\theta c)cc^\top)d\theta.
    \end{aligned}
\end{equation*}
we have
\begin{equation*}
    \begin{aligned}
        &\Bigg|\mathbb{E}\Bigg[\int_{t_0}^{t_0+\delta}\int_Z\phi(t_0+\delta,X^{t_0,x_0,u}_{r-}+c(r,X^{t_0,x_0,u}_{r-},u_r,z))-\phi(t_0+\delta,X^{t_0,x_0,u}_{r-})\\
        &-\langle D\phi(t_0+\delta,X^{t_0,x_0,u}_{r-}),c(r,X^{t_0,x_0,u}_{r-},u_r,z)\rangle-\phi(t_0+\delta,x_0+c(r,x_0,u_r,z))\\&+\phi(t_0+\delta,x_0)+\langle D\phi(t_0+\delta,x_0), c(r,x_0,u_r,z)\rangle N(dr,dz)\mid\mathcal{F}_{t_0}\Bigg]\Bigg|\\
        \le &C\mathbb{E}\left[\int_{t_0}^{t_0+\delta}\int_Z\rho^2(z)\left(|X^{t_0,x_0,u}_{r-}-x_0|+|X^{t_0,x_0,u}_{r-}-x_0|^2\right)N(dr,dz)\mid\mathcal{F}_{t_0}\right]\\
        =&C\mathbb{E}\left[\int_{t_0}^{t_0+\delta}\int_Z\rho^2(z)\left(|X^{t_0,x_0,u}_{r}-x_0|+|X^{t_0,x_0,u}_{r}-x_0|^2\right)dr\lambda(dz)\mid\mathcal{F}_{t_0}\right]\\
        =&o(\delta).
    \end{aligned}
\end{equation*}
Similarly, we can show 
\begin{equation*}
    \mathbb{E}\left[\int_{t_0}^{t_0+\delta}\int_Z\left|h(r,X^{t_0,x_0,u}_{r-},u_r,z)-h(r,x_0,u_r,z)\right|N(dr,dz)\mid\mathcal{F}_{t_0}\right]=o(\delta).
\end{equation*}
Then
\begin{equation*}
    \begin{aligned}
        \phi(t_0,x_0)&-\phi(t_0+\delta,x_0)\le\esssup_{u\in\mathcal{U}^{t_0,t_0+\delta}}\mathbb{E}\Bigg[\int_{t_0}^{t_0+\delta}H_0(r,x_0,D\phi(r,x_0),D^2\phi(r,x_0),u_r)dr\\&+\int_{t_0}^{t_0+\delta}\int_ZG_0(\phi,\phi)(r,x_0,u_r,z)N(dr,dz)\mid\mathcal{F}_{t_0}\Bigg]+o(\delta).
    \end{aligned}
\end{equation*}
Let $u=u^c+u^d$ be the decomposition of $u$, according to Proposition \ref{decom}, we know
\begin{equation*}
    \begin{aligned}
        \phi(t_0,x_0)&-\phi(t_0+\delta,x_0)\\ \le&\esssup_{u\in\mathcal{U}^{t_0,t_0+\delta}_c}\mathbb{E}\Bigg[\int_{t_0}^{t_0+\delta}H_0(r,x_0,D\phi(r,x_0),D^2\phi(r,x_0),u_r)dr\mid\mathcal{F}_{t_0}\Bigg]\\&+\esssup_{u\in\mathcal{U}^{t_0,t_0+\delta}_d}\mathbb{E}\Bigg[\int_{t_0}^{t_0+\delta}\int_ZG_0(\phi,\phi)(r,x_0,u_r,z)N(dr,dz)\mid\mathcal{F}_{t_0}\Bigg]+o(\delta),\\
        \le & \int_{t_0}^{t_0+\delta} H(r,x_0,D\phi(r,x_0),D^2\phi(r,x_0))dr\\
        &+\mathbb{E}\Bigg[\int_{t_0}^{t_0+\delta}\int_Z \sup_{u\in U}G_0(\phi,\phi)(r,x_0,u,z)N(dr,dz)\mid\mathcal{F}_{t_0}\Bigg]+o(\delta)\\
        =&\int_{t_0}^{t_0+\delta} H(r,x_0,D\phi(r,x_0),D^2\phi(r,x_0))dr+\int_{t_0}^{t_0+\delta}G\phi(r,x_0)dr+o(\delta).
    \end{aligned}
\end{equation*}
Dividing both sides by $\delta$, we show $v(t,x)$ is a viscosity subsolution by letting $\delta\to 0$.

We next prove that \(v\) is a viscosity supersolution. Let $\phi\in C^2([0,T]\times\mathbb{R}^n)$ such that $\phi\le v$ and $\phi(t_0,x_0)=v(t_0,x_0)$ for some $(t_0,x_0)\in [0,T)\times\mathbb{R}^n$. Choose $\delta$ small enough such that $t_0+\delta<T$. In a similar way, we can obtain
\begin{equation*}
    \begin{aligned}
        \phi(t_0,x_0)&-\phi(t_0+\delta,x_0)\\ \ge&\esssup_{u\in\mathcal{U}^{t_0,t_0+\delta}_c}\mathbb{E}\Bigg[\int_{t_0}^{t_0+\delta}H_0(r,x_0,D\phi(r,x_0),D^2\phi(r,x_0),u_r)dr\mid\mathcal{F}_{t_0}\Bigg]\\&+\esssup_{u\in\mathcal{U}^{t_0,t_0+\delta}_d}\mathbb{E}\Bigg[\int_{t_0}^{t_0+\delta}\int_ZG_0(\phi,\phi)(r,x_0,u_r,z)N(dr,dz)\mid\mathcal{F}_{t_0}\Bigg]+o(\delta),
    \end{aligned}
\end{equation*}
By measurable selection theorem, for any $\epsilon>0$, there are product measurable functions $u^c(t,x),u^d(t,x,z)$ such that for any $(t,x,z)$,
\begin{equation*}
    \begin{aligned}
        &H_0(t,x,D\phi(t,x),D^2\phi(t,x),u^c(t,x))
        \ge  H(t,x,D\phi(t,x),D^2\phi(t,x))-\epsilon\\
        &G_0(\phi,\phi)(t,x,u^d(t,x,z),z)
        \ge \sup_{u\in U}G_0(\phi,\phi)(t,x,u,z)-\epsilon\rho^2(z).
    \end{aligned}
\end{equation*}
Then by choosing $u^c_r(\omega)=u^c(r,x_0),u^d_r(\omega)=\sum_{n=1}^{\infty}u^d(T_n,x_0,\beta_{T_n})I_{\llbracket T_n\rrbracket}(r)$,
\begin{equation*}
    \begin{aligned}
        \phi(t_0,x_0)&-\phi(t_0+\delta,x_0) \ge\int_{t_0}^{t_0+\delta}\left(H(r,x_0,D\phi(r,x_0),D^2\phi(r,x_0))-\epsilon\right) dr\\&+\mathbb{E}\Bigg[\int_{t_0}^{t_0+\delta}\int_Z\left(\sup_{u\in U}G_0(\phi,\phi)(r,x_0,u,z)-\epsilon\rho^2(z)\right) N(dr,dz)\mid\mathcal{F}_{t_0}\Bigg]+o(\delta),
    \end{aligned}
\end{equation*}
Since $\sup_{u\in U}G_0(\phi,\phi)(r,x_0,u,z)-\epsilon\rho^2(z)$ is predictable, we obtain $v(t,x)$ is a supersolution by first letting $\delta\to 0$, then letting $\epsilon\to0$.
\end{proof}

\begin{remark}
    We briefly discuss how to construct an optimal control from the value function. Suppose that \(v\in C^{1,2}([0,T]\times\mathbb R^n)\), and that there exist Borel measurable functions \(\bar u^c(t,x)\) and \(\bar u^d(t,x,z)\), taking values in \(U\), such that
\[
\begin{aligned}
&H_0(t,x,D_xv(t,x),D_x^2v(t,x),\bar u^c(t,x))
=H(t,x,D_xv(t,x),D_x^2v(t,x)),\\
&G_0(v,v)(t,x,\bar u^d(t,x,z),z)
=\sup_{u\in U}G_0(v,v)(t,x,u,z).
\end{aligned}
\]
For any initial condition \((t,x)\), define the feedback control by
\[
\bar u_s=
\begin{cases}
\bar u^c(s,\bar X_{s-}), &(s,\omega)\notin D,\\
\bar u^d(s,\bar X_{s-},\beta_s), &(s,\omega)\in D,
\end{cases}
\qquad s\in(t,T],
\]
where \(D=\bigcup_{n\ge1}\llbracket T_n\rrbracket\). Suppose that the corresponding closed-loop system admits a solution \(\bar X\), and that \(\bar u\in\mathcal U^{t,T}\).
We can easily verify that \(\bar u\) is an optimal control. 
\end{remark}

For uniqueness, we first introduce
\begin{lemma}\label{l6}
Under Assumption \ref{ass1}, Assumption \ref{ass2}, let $V$ be a subsolution and $U$ be a supersolution of (\ref{hjb}). Then $w:=V-U$ is a viscosity subsolution of the following equation:
\begin{equation}\label{hjb0}
\left\{
\begin{aligned}
        &-\frac{\partial w}{\partial t}(t,x)=\sup_{u\in U}\Bigg(\left\langle Dw(t,x),b(t,x,u)\right\rangle+{\frac{1}{2}}\text{Tr}(\sigma\sigma^{\top}(t,x,u)D^2w(t,x))\Bigg)
        \\&+\int_{Z}\sup_{u\in U}\Big(w(t,x+c(t,x,u,z))-w(t,x)-\langle Dw(t,x), c(t,x,u,z)\rangle\Big)\lambda(dz)\\
       &\ w(T,x)\le 0.
\end{aligned}
\right.
\end{equation}
\end{lemma}
\begin{proof}
    Let $\phi\in C^2([0,T]\times\mathbb{R}^n)$ and let $(t_0,x_0)\in(0,T)\times\mathbb{R}^n$ be a strict global maximum point of $w-\phi$. For $\epsilon,\alpha>0$, we introduce the function 
    \begin{equation}
        \psi_{\epsilon,\alpha}(t,x,s,y)=V(t,x)-U(s,y)-\Phi(t,x,s,y),
    \end{equation}
    where $\Phi(t,x,s,y)=\frac{|x-y|^2}{\epsilon^2}+\frac{(t-s)^2}{\alpha^2}+\phi(t,x)$.
    Then there exists a sequence $(\bar{t},\bar{x},\bar{s},\bar{y})$ and $R>0$ such that 
    \begin{enumerate}
        \item $(\bar{t},\bar{x},\bar{s},\bar{y})$ is a global maximum point of $\psi_{\epsilon,\alpha}$ in $([0,T]\times B_R)^2$, where $B_R$ is the closed ball in $\mathbb{R}^n$ with radius $R$.
        \item $(\bar{t},\bar{x})\to (t_0,x_0),(\bar{s},\bar{y})\to (t_0,x_0)$ as $(\epsilon,\alpha)\to 0$. 
        \item $\frac{|\bar{x}-\bar{y}|^2}{\epsilon^2},\frac{(\bar{t}-\bar{s})^2}{\alpha^2}\to 0$ as $(\epsilon,\alpha)\to 0$.
    \end{enumerate}
 Modifying $\psi_{\epsilon,\alpha}$ by adding terms of the form $\chi(x),\chi(y)$ with supports in $B^c_{R\over 2}$, we may assume that $(\bar{t},\bar{x},\bar{s},\bar{y})$ is a global maximum point of $\psi_{\epsilon,\alpha}$ in $([0,T]\times\mathbb{R}^n)^2$. Let $\lambda(t,x)=\Phi(t,x,\bar{s},\bar{y})-\Phi(\bar{t},\bar{x},\bar{s},\bar{y})+V(\bar{t},\bar{x}),\theta(s,y)=\Phi(\bar{t},\bar{x},\bar{s},\bar{y})-\Phi(\bar{t},\bar{x},s, y)+U(\bar{s},\bar{y}).$ 
Now for $\kappa>0$, we set 
\begin{equation*}
\begin{aligned}
    \Phi_{\kappa}(z)&=\sup_{|Z-z|\le1}\left\{\Phi(Z)-D_{(t,x,s,y)}\Phi(\bar{z})\cdot(Z-z)-\frac{|Z-z|^2}{2\kappa}\right\},\\
    z&=(t,x,s,y),\qquad \bar z=(\bar t,\bar x,\bar s,\bar y).
\end{aligned}
\end{equation*}
\begin{claim}
There are $X,Y\in\mathbb{S}^n$ such that 
\begin{equation*}
    \begin{pmatrix} 
X & 0 \\ 
0 & -Y 
\end{pmatrix} 
\le 
\frac{4}{\epsilon^2} 
\begin{pmatrix} 
I_n & -I_n \\ 
-I_n & I_n 
\end{pmatrix}+
\begin{pmatrix} 
D^2 \phi(\bar{t}, \bar{x}) & 0 \\ 
0 & 0 
\end{pmatrix}.
\end{equation*}
Moreover, for any $\delta>0$, we have
\begin{equation}\label{lambda}
    \begin{aligned}
        \frac{\partial \lambda}{\partial t}(\bar{t},\bar{x})+H(\bar{t},\bar{x},D\lambda(\bar{t},\bar{x}),X)+G^{\delta}(V,\lambda)(\bar{t},\bar{x})\ge 0.\\
    \end{aligned}
\end{equation}
\begin{equation}\label{theta}
             \frac{\partial \theta}{\partial t}(\bar{s},\bar{y})+H(\bar{s},\bar{y},D\theta(\bar{s},\bar{y}),Y)+G^{\delta}(U,\theta)(\bar{s},\bar{y})\le 0.
\end{equation}
\end{claim}
\begin{proof}
Let
\[
\begin{aligned}
 p&=\left(\frac{2(\bar{t}-\bar{s})}{\alpha^2}+\frac{\partial\phi}{\partial t}(\bar{t},\bar{x}),
 \frac{2(\bar{x}-\bar{y})}{\epsilon^2}+D\phi(\bar{t},\bar{x})\right), \\
 q&=\left(-\frac{2(\bar{t}-\bar{s})}{\alpha^2},-\frac{2(\bar{x}-\bar{y})}{\epsilon^2}\right).
\end{aligned}
\] Fix $\bar{K}>0$ sufficiently large. By the nonlocal Jensen--Ishii lemma in \cite{barlesSecondorderEllipticIntegrodifferential2008}, there exists $\bar{\kappa}=\bar{\kappa}(\bar{K})>0$ such that for any $\bar{\kappa}(\bar{K})>\kappa>0$, there is a sequence \[
(t_{\kappa,j},x_{\kappa,j},s_{\kappa,j},y_{\kappa,j})\to(\bar{t},\bar{x},\bar{s},\bar{y}),
\qquad p_{\kappa,j}\to p,\quad q_{\kappa,j}\to q
\]
as $j\to\infty$, a sequence of matrices $\mathbb{X}_{\kappa,j},\mathbb{Y}_{\kappa,j}\in\mathbb{S}^{n+1}$ 
and a sequence of smooth functions $\Phi_{\kappa,j}$ converging to $\Phi_{\kappa}$ in $C^2(B((\bar{t},\bar{x},\bar{s},\bar{y}),\bar{K}))$ and uniformly in $\mathbb{R}^{2(n+1)}$ , such that
\begin{enumerate}
    \item $(t_{\kappa,j},x_{\kappa,j},s_{\kappa,j},y_{\kappa,j})$ is a global maximum point of $V(t,x)-U(s,y)-\Phi_{\kappa,j}$,
    \item
    \[
    \begin{aligned}
    p_{\kappa,j}&=D_{(t,x)}\Phi_{\kappa,j}(t_{\kappa,j},x_{\kappa,j},s_{\kappa,j},y_{\kappa,j}), \\
    q_{\kappa,j}&=D_{(s,y)}\Phi_{\kappa,j}(t_{\kappa,j},x_{\kappa,j},s_{\kappa,j},y_{\kappa,j}).
    \end{aligned}
    \]
    \item $(p_{\kappa,j},\mathbb{X}_{\kappa,j})\in J^+V(t_{\kappa,j},x_{\kappa,j}),(-q_{\kappa,j},\mathbb{Y}_{\kappa,j})\in J^-U(s_{\kappa,j},y_{\kappa,j})$,
    \item \begin{equation}\label{ish}
   -{1\over \kappa}I_{2(n+1)}\le \begin{pmatrix} 
\mathbb{X}_{\kappa,j} & 0 \\ 
0 & -\mathbb{Y}_{\kappa,j} 
\end{pmatrix} 
\le D^2_{(t,x,s,y)}\Phi_{\kappa,j}(t_{\kappa,j},x_{\kappa,j},s_{\kappa,j},y_{\kappa,j}),
\end{equation}
\end{enumerate}

Let $X_{\kappa,j}$ and $Y_{\kappa,j}$ denote the spatial blocks of $\mathbb X_{\kappa,j}$ and $\mathbb Y_{\kappa,j}$, respectively. Define
\begin{equation*}
\begin{aligned}
\lambda_{\kappa,j}(t,x)
=\Phi_{\kappa,j}(t,x,s_{\kappa,j},y_{\kappa,j})-\Phi_{\kappa,j}
(t_{\kappa,j},x_{\kappa,j},s_{\kappa,j},y_{\kappa,j})
+V(t_{\kappa,j},x_{\kappa,j}),
\end{aligned}
\end{equation*}
\begin{equation*}
\begin{aligned}
\theta_{\kappa,j}(s,y)
=-\Phi_{\kappa,j}(t_{\kappa,j},x_{\kappa,j},s,y)+\Phi_{\kappa,j}
(t_{\kappa,j},x_{\kappa,j},s_{\kappa,j},y_{\kappa,j})
+U(s_{\kappa,j},y_{\kappa,j}).
\end{aligned}
\end{equation*}
Clearly $\lambda_{\kappa,j}\ge V,\theta_{\kappa,j}\le U$, and
\begin{equation*}
    D_{(t,x)}\lambda_{\kappa,j}(t_{\kappa,j},x_{\kappa,j})
=p_{\kappa,j},
D_{(s,y)}\theta_{\kappa,j}(s_{\kappa,j},y_{\kappa,j})
=-q_{\kappa,j}.
\end{equation*}
Moreover, the fourth property  implies
\begin{equation*}
    \mathbb X_{\kappa,j}
\le D_{(t,x)}^2\lambda_{\kappa,j}(t_{\kappa,j},x_{\kappa,j}),
\qquad
\mathbb Y_{\kappa,j}
\ge D_{(s,y)}^2\theta_{\kappa,j}(s_{\kappa,j},y_{\kappa,j}).
\end{equation*}
Therefore, Lemma \ref{l6.6} gives, for every \(\delta>0\),
\begin{equation}\label{e1}
\begin{aligned}
0\le
{\partial\lambda_{\kappa,j}\over\partial t}(t_{\kappa,j},x_{\kappa,j})
&+H\bigl(t_{\kappa,j},x_{\kappa,j},
D_x\lambda_{\kappa,j}(t_{\kappa,j},x_{\kappa,j}),
X_{\kappa,j}\bigr)\\
&+G^\delta(V,\lambda_{\kappa,j})
(t_{\kappa,j},x_{\kappa,j}),
\end{aligned}
\end{equation}
\begin{equation}\label{e2}
\begin{aligned}
0\ge
{\partial\theta_{\kappa,j}\over\partial s}(s_{\kappa,j},y_{\kappa,j})
&+H\bigl(s_{\kappa,j},y_{\kappa,j},
D_y\theta_{\kappa,j}(s_{\kappa,j},y_{\kappa,j}),
Y_{\kappa,j}\bigr)\\
&+G^\delta(U,\theta_{\kappa,j})
(s_{\kappa,j},y_{\kappa,j}).
\end{aligned}
\end{equation}
For fixed \(\kappa\), the matrix bounds and the \(C^2\) convergence of \(\Phi_{\kappa,j}\) imply that, along a subsequence,
\[
X_{\kappa,j}\to X_\kappa,
\qquad
Y_{\kappa,j}\to Y_\kappa.
\]
Define
\[
\lambda_\kappa(t,x)
=
\Phi_\kappa(t,x,\bar s,\bar y)
-\Phi_\kappa(\bar t,\bar x,\bar s,\bar y)
+V(\bar t,\bar x),
\]
\[
\theta_\kappa(s,y)
=
-\Phi_\kappa(\bar t,\bar x,s,y)
+\Phi_\kappa(\bar t,\bar x,\bar s,\bar y)
+U(\bar s,\bar y).
\]
We know $\lambda_{\kappa,j}\to\lambda_{\kappa}$ (resp. $\theta_{\kappa,j}\to\theta_{\kappa}$) in $C^2(B((\bar{t},\bar{x}),\bar{K}))$ (resp. $C^2(B((\bar{s},\bar{y}),\bar{K}))$).
Since the contact points remain bounded,
\[
|c(t_{\kappa,j},x_{\kappa,j},u,z)|\le C\rho(z),
\qquad
|h(t_{\kappa,j},x_{\kappa,j},u,z)|\le C\rho^2(z).
\]
Thus all relevant jump segments lie in a fixed compact set. Taking \(\bar K\) sufficiently large, the \(C^2\) convergence and Taylor's formula yield
\begin{equation}\label{e3}
    \sup_{u\in U}
\left|
G_0(\lambda_{\kappa,j},\lambda_{\kappa,j})
(t_{\kappa,j},x_{\kappa,j},u,z)
\right|
\le C_\kappa\rho^2(z),
\end{equation}
uniformly in $j$. Then by the dominated convergence theorem we have
\begin{equation*}
    \int_{Z_{\delta}}\sup_{u\in U}G_0(\lambda_{\kappa,j},\lambda_{\kappa,j})(t_{\kappa,j},x_{\kappa,j},u,z)\lambda(dz)\to\int_{Z_{\delta}}\sup_{u\in U}G_0(\lambda_{\kappa},\lambda_{\kappa})(\bar{t},\bar{x},u,z)\lambda(dz)
\end{equation*}
Similarly, we can show
\begin{equation*}
\int_{Z\backslash Z_{\delta}}\sup_{u\in U}G_0(V,\lambda_{\kappa,j})(t_{\kappa,j},x_{\kappa,j},u,z)\lambda(dz)\to\int_{Z\backslash Z_{\delta}}\sup_{u\in U}G_0(V,\lambda_{\kappa})(\bar{t},\bar{x},u,z)\lambda(dz).
\end{equation*}
Then we have
\begin{equation}\label{e1z}
\begin{aligned}
0\le
{\partial\lambda_{\kappa}\over\partial t}(\bar{t},\bar{x})
&+H\bigl(\bar{t},\bar{x},
D_x\lambda_{\kappa}(\bar{t},\bar{x}),
X_{\kappa}\bigr)+G^\delta(V,\lambda_{\kappa})
(\bar{t},\bar{x}),
\end{aligned}
\end{equation}
\begin{equation}\label{e2z}
\begin{aligned}
0\ge
{\partial\theta_{\kappa}\over\partial s}(\bar{s},\bar{y})
&+H\bigl(\bar{s},\bar{y},
D_y\theta_{\kappa}(\bar{s},\bar{y}),
Y_{\kappa}\bigr)+G^\delta(U,\theta_{\kappa})
(\bar{s},\bar{y}).
\end{aligned}
\end{equation}
To obtain matrices bounded independently of \(\kappa\), set
\[
F=
\begin{pmatrix}
D^2\phi(\bar t,\bar x)&0\\
0&0
\end{pmatrix},
\qquad
M=
\begin{pmatrix}
I_n&-I_n\\
-I_n&I_n
\end{pmatrix},
\]
\[
E_\kappa=
\begin{pmatrix}
X_\kappa&0\\
0&-Y_\kappa
\end{pmatrix}-F,
\qquad
A_\kappa=D_{x,y}^2\Phi_\kappa(\bar t,\bar x,\bar s,\bar y)-F.
\]
Then $E_\kappa\le A_\kappa,
A_\kappa\to A_0:=\frac{2}{\epsilon^2}M.$
Take \(\mu=\epsilon^2/4\), and choose \(L\) so large that
$L>\|A_\kappa\|+\mu^{-1}$ for all sufficiently small \(\kappa\). Let \(E_\kappa^{[L]}\) be obtained by replacing each eigenvalue of \(E_\kappa\) below \(-L\) by \(-L\). Then
\begin{equation}\label{ebou}
E_\kappa\le E_\kappa^{[L]},
\qquad
-LI_{2n}\le E_\kappa^{[L]}
\le A_\kappa+\mu A_\kappa^2.
\end{equation}

Indeed, if \(v=v_1+v_2\), where \(v_2\) is the orthogonal projection onto the truncated spectral subspace, then
\[
\begin{aligned}
v^\top E_\kappa^{[L]}v
&=v_1^\top E_\kappa v_1-L|v_2|^2\\
&\le v^\top A_\kappa v
+2|v_2|\,|A_\kappa v|
-(L-\|A_\kappa\|)|v_2|^2\\
&\le v^\top A_\kappa v
+\mu|A_\kappa v|^2.
\end{aligned}
\]
Define
\[
\begin{pmatrix}
\widehat X_\kappa&0\\
0&-\widehat Y_\kappa
\end{pmatrix}
=E_\kappa^{[L]}+F.
\]
Then
\[
\widehat X_\kappa\ge X_\kappa,
\qquad
\widehat Y_\kappa\le Y_\kappa.
\]
Since \(H\) is nondecreasing in its matrix argument, (\ref{e1z})(\ref{e2z}) remain valid after replacing \(X_\kappa,Y_\kappa\) with \(\widehat X_\kappa,\widehat Y_\kappa\).
By (\ref{ebou}), these modified matrices are uniformly bounded. Passing to a subsequence, let
\[
\widehat X_\kappa\to X,\qquad
\widehat Y_\kappa\to Y
\quad\text{as }\kappa\downarrow0.
\]
Using \(M^2=2M\), we obtain
\[
\begin{pmatrix}
X&0\\
0&-Y
\end{pmatrix}
\le
F+A_0+\frac{\epsilon^2}{4}A_0^2
=
\frac{4}{\epsilon^2} 
\begin{pmatrix} 
I_n & -I_n \\ 
-I_n & I_n 
\end{pmatrix}+
\begin{pmatrix} 
D^2 \phi(\bar{t}, \bar{x}) & 0 \\ 
0 & 0 
\end{pmatrix}.
\]
Finally, \(\Phi_\kappa\to\Phi\) locally in \(C^2\), and hence
\(\lambda_\kappa\to\lambda\) and \(\theta_\kappa\to\theta\) in \(C^2\) on the relevant compact sets. Their large-jump terms agree with those of \(\lambda,\theta\), since the spatial gradients agree at the contact points. For the small-jump terms,
\[
\begin{aligned}
&\left|
\int_{Z_{\delta}}\sup_{u\in U}G_0(\lambda_\kappa,\lambda_\kappa)(\bar t,\bar x,u,z)
-\sup_{u\in U}G_0(\lambda,\lambda)(\bar t,\bar x,u,z)\lambda(dz)
\right|\\
&\qquad\le
C\|D_x^2(\lambda_\kappa-\lambda)\|_{L^\infty(K)}
\int_{Z_\delta}\rho^2(z)\lambda(dz)
\longrightarrow0,
\end{aligned}
\]
where \(K\) contains the relevant jump segments. The analogous convergence holds for the supersolution.
Letting \(\kappa\downarrow0\) in the modified versions of (\ref{e1z})(\ref{e2z}), we conclude that
\begin{equation*}
  {\partial\lambda\over\partial t}(\bar t,\bar x)
+H\bigl(\bar t,\bar x,D_x\lambda(\bar t,\bar x),X\bigr)
+G^\delta(V,\lambda)(\bar t,\bar x)\ge0,
\end{equation*}
and
\begin{equation*}
{\partial\theta\over\partial s}(\bar s,\bar y)
+H\bigl(\bar s,\bar y,D_y\theta(\bar s,\bar y),Y\bigr)
+G^\delta(U,\theta)(\bar s,\bar y)\le0. 
\end{equation*}
All matrix subsequences can be chosen independently of \(\delta\). Thus the same pair \(X,Y\) satisfies these inequalities for every \(\delta>0\).
\end{proof}
Now we go back to the proof of Lemma \ref{l6}. Set $\bar p=2(\bar x-\bar y)/\epsilon^2$. We have the following estimate
\begin{equation*}
    \begin{aligned}
        &H(\bar{t},\bar{x},D\lambda(\bar{t},\bar{x}),X)-H(\bar{s},\bar{y},D\theta(\bar{s},\bar{y}),Y)\\
        \le &\sup_{u\in U}(f(\bar{t},\bar{x},u)-f(\bar{s},\bar{y},u))+\sup_{u\in U}\left\langle \frac{2(\bar{x}-\bar{y})}{\epsilon^2},b(\bar{t},\bar{x},u)-b(\bar{s},\bar{y},u)\right\rangle\\&+\sup_{u\in U}\left(\left\langle D\phi(\bar{t},\bar{x}),b(\bar{t},\bar{x},u)\right\rangle+{\frac{1}{2}}\text{Tr}(\sigma\sigma^{\top}(\bar{t},\bar{x},u)X)-{\frac{1}{2}}\text{Tr}(\sigma\sigma^{\top}(\bar{s},\bar{y},u)Y)\right)\\
        \le &\sup_{u\in U}\left(\left\langle
        D\phi(\bar{t},\bar{x}),b(\bar{t},\bar{x},u)\right\rangle+{\frac{1}{2}}\text{Tr}(\sigma\sigma^{\top}(\bar{t},\bar{x},u)D^2\phi(\bar{t},\bar{x}))\right)\\&+\sup_{u\in U}(f(\bar{t},\bar{x},u)-f(\bar{s},\bar{y},u))+C\frac{|\bar{x}-\bar{y}|^2}{\epsilon^2}+C\frac{|\bar{t}-\bar{s}|^2}{\epsilon^2}.
    \end{aligned}
\end{equation*}
For the jump term, we have
\begin{equation*}
    \begin{aligned}
        &G^{\delta}(V,\lambda)(\bar{t},\bar{x})-G^{\delta}(U,\theta)(\bar{s},\bar{y})\\
        \le& \int_{Z_{\delta}}\sup_{u\in U}\left(G_0(\lambda,\lambda)(\bar{t},\bar{x},u,z)-G_0(\theta,\theta)(\bar{s},\bar{y},u,z)\right)\lambda(dz)\\
        +&\int_{Z\backslash Z_{\delta}}\sup_{u\in U}\left(G_0(V,\lambda)(\bar{t},\bar{x},u,z)-G_0(U,\theta)(\bar{s},\bar{y},u,z)\right)\lambda(dz).
    \end{aligned}
\end{equation*}
Since 
\begin{equation*}
    \begin{aligned}
        &G_0(\lambda,\lambda)(\bar{t},\bar{x},u,z)\\=&h(\bar{t},\bar{x},u,z)+\lambda(\bar{t},\bar{x}+c(\bar{t},\bar{x},u,z))-\lambda(\bar{t},\bar{x})-\langle D\lambda(\bar{t},\bar{x}),c(\bar{t},\bar{x},u,z)\rangle\\
        =&h(\bar{t},\bar{x},u,z)+\phi(\bar{t},\bar{x}+c(\bar{t},\bar{x},u,z))-\phi(\bar{t},\bar{x})-\langle D\phi(\bar{t},\bar{x}),c(\bar{t},\bar{x},u,z)\rangle\\
        &+\frac{|c(\bar{t},\bar{x},u,z)|^2}{\epsilon^2},
    \end{aligned}
\end{equation*}
\begin{equation*}
    \begin{aligned}
        &G_0(\theta,\theta)(\bar{s},\bar{y},u,z)
        =h(\bar{s},\bar{y},u,z)-\frac{|c(\bar{s},\bar{y},u,z)|^2}{\epsilon^2},
    \end{aligned}
\end{equation*}
we have 
\begin{equation*}
    \begin{aligned}
        &\int_{Z_{\delta}}\sup_{u\in U}\left(G_0(\lambda,\lambda)(\bar{t},\bar{x},u,z)-G_0(\theta,\theta)(\bar{s},\bar{y},u,z)\right)\lambda(dz)\\
        \le &\int_{Z_{\delta}}\sup_{u\in U}\left(\phi(\bar{t},\bar{x}+c(\bar{t},\bar{x},u,z))-\phi(\bar{t},\bar{x})-\langle D\phi(\bar{t},\bar{x}),c(\bar{t},\bar{x},u,z)\rangle\right)\lambda(dz)\\
        &+\int_{Z_{\delta}}\sup_{u\in U}\left(h(\bar{t},\bar{x},u,z)-h(\bar{s},\bar{y},u,z)+\frac{|c(\bar{t},\bar{x},u,z)|^2}{\epsilon^2}+\frac{|c(\bar{s},\bar{y},u,z)|^2}{\epsilon^2}\right)\lambda(dz)
    \end{aligned}
\end{equation*}
Noticing that 
\begin{equation*}
    \psi_{\epsilon,\alpha}(\bar{t},\bar{x},\bar{s},\bar{y})\ge \psi_{\epsilon,\alpha}(\bar{t},\bar{x}+c(\bar{t},\bar{x},u,z),\bar{s},\bar{y}+c(\bar{s},\bar{y},u,z)),
\end{equation*}
we have
\begin{equation*}
    \begin{aligned}
        &V(\bar{t},\bar{x}+c(\bar{t},\bar{x},u,z))-V(\bar{t},\bar{x})-\langle \bar{p}+D\phi(\bar{t},\bar{x}), c(\bar{t},\bar{x},u,z)\rangle\\
        &-\left( U(\bar{s},\bar{y}+c(\bar{s},\bar{y},u,z))-U(\bar{s},\bar{y})-\langle \bar{p}, c(\bar{s},\bar{y},u,z)\rangle\right)\\
        \le & \phi(\bar{t},\bar{x}+c(\bar{t},\bar{x},u,z))-\phi(\bar{t},\bar{x})-\langle D\phi(\bar{t},\bar{x}), c(\bar{t},\bar{x},u,z)\rangle\\
        &+\frac{|c(\bar{t},\bar{x},u,z)-c(\bar{s},\bar{y},u,z)|^2}{\epsilon^2}
    \end{aligned}
\end{equation*}
and
\begin{equation*}
    \begin{aligned}
        &\int_{Z\backslash Z_{\delta}}\sup_{u\in U}\left(G_0(V,\lambda)(\bar{t},\bar{x},u,z)-G_0(U,\theta)(\bar{s},\bar{y},u,z)\right)\lambda(dz)\\
        \le &\int_{Z\backslash Z_{\delta}}\sup_{u\in U}\left(\phi(\bar{t},\bar{x}+c(\bar{t},\bar{x},u,z))-\phi(\bar{t},\bar{x})-\langle D\phi(\bar{t},\bar{x}), c(\bar{t},\bar{x},u,z)\rangle\right)\lambda(dz)\\
        &+C\frac{|\bar{t}-\bar{s}|^2+|\bar{x}-\bar{y}|^2}{\epsilon^2}
    \end{aligned}
\end{equation*}
Then subtracting (\ref{theta}) from (\ref{lambda}) we have
\begin{equation*}
\begin{aligned}
     0\le&\frac{\partial\phi}{\partial t}(\bar{t},\bar{x})+\sup_{u\in U}\left(\left\langle D\phi(\bar{t},\bar{x}),b(\bar{t},\bar{x},u)\right\rangle+{\frac{1}{2}}\text{Tr}(\sigma\sigma^{\top}(\bar{t},\bar{x},u)D^2\phi(\bar{t},\bar{x}))\right)
     \\
     &+\int_{Z}\sup_{u\in U}\left(\phi(\bar{t},\bar{x}+c(\bar{t},\bar{x},u,z))-\phi(\bar{t},\bar{x})-\langle D\phi(\bar{t},\bar{x}), c(\bar{t},\bar{x},u,z)\rangle\right)\lambda(dz)\\
     &+\sup_{u\in U}(f(\bar{t},\bar{x},u)-f(\bar{s},\bar{y},u))+C\frac{|\bar{t}-\bar{s}|^2+|\bar{x}-\bar{y}|^2}{\epsilon^2}\\
     &+\int_{Z_{\delta}}\sup_{u\in U}\left(h(\bar{t},\bar{x},u,z)-h(\bar{s},\bar{y},u,z)+\frac{|c(\bar{t},\bar{x},u,z)|^2}{\epsilon^2}+\frac{|c(\bar{s},\bar{y},u,z)|^2}{\epsilon^2}\right)\lambda(dz)
\end{aligned}
\end{equation*}
First, by letting $\alpha\to 0$, the term $|\bar{t}-\bar{s}|^2\to0$. Then by letting $\delta\to 0$, the integral on $Z_{\delta}$ goes to $0$. Finally by letting $\epsilon\to 0$, we obtain
\begin{equation*}
\begin{aligned}
      0\le &\frac{\partial\phi}{\partial t}(t_0,x_0)+\sup_{u\in U}\Bigg(\left\langle D\phi(t_0,x_0),b(t_0,x_0,u)\right\rangle+{\frac{1}{2}}\text{Tr}(\sigma\sigma^{\top}(t_0,x_0,u)D^2\phi(t_0,x_0))\Bigg)\\
      +&\int_{Z}\sup_{u\in U}\left(\phi(t_0,x_0+c(t_0,x_0,u,z))-\phi(t_0,x_0)-\langle D\phi(t_0,x_0), c(t_0,x_0,u,z)\rangle\right)\lambda(dz)
\end{aligned}
\end{equation*}
Then by Lemma \ref{l5}, we obtain the results.
\end{proof}

\begin{theorem}
    Under Assumption \ref{ass1}, Assumption \ref{ass2}, there exists at most one viscosity solution $V$ of (\ref{hjb}) such that 
    \begin{equation*}
        \lim_{|x|\to \infty}|V(t,x)|e^{-A\ln^2{|x|}}=0,
    \end{equation*}
    uniformly for $t\in [0,T]$, for some $A>0$.
\end{theorem}
\begin{proof}

Set
\[
\psi(x)
=
\left[\frac{1}{2}\ln(1+|x|^2)+1\right]^2
\]
and
\[
\chi(t,x)
=
\exp\bigl\{[C_1(T-t)+A]\psi(x)\bigr\}.
\]
As in Lemma 3.8 of \cite{barlesBackwardStochasticDifferential1997}, we have
\[
|D\chi(t,x)|
\le
C\chi(t,x)
\frac{\sqrt{\psi(x)}}{\sqrt{1+|x|^2}},
\qquad
|D^2\chi(t,x)|
\le
C\chi(t,x)
\frac{\psi(x)}{1+|x|^2}.
\]
In our equation, there is a supremum taken
inside the integral. However, under the assumption
\[
|c(t,x,u,z)|\le C\rho(z),
\]
the estimate of the nonlocal term is uniform with respect to
$u\in U$. Then, Taylor's formula and the derivative
estimates yield
\begin{equation*}
    \begin{aligned}
&\sup_{u\in U}
\Big[
\chi\bigl(t,x+c(t,x,u,z)\bigr)-\chi(t,x)
-\bigl\langle D\chi(t,x),c(t,x,u,z)\bigr\rangle
\Big]\\
&\quad\le
C\chi(t,x)
\frac{\psi(x)}{1+|x|^2}\rho^2(z).
\end{aligned}
\end{equation*}
Consequently,
\begin{equation*}
    \begin{aligned}
&\int_Z\sup_{u\in U}
\Big[
\chi\bigl(t,x+c(t,x,u,z)\bigr)-\chi(t,x)
-\bigl\langle D\chi(t,x),c(t,x,u,z)\bigr\rangle
\Big]\lambda(dz)\\
&\quad\le
C\chi(t,x)
\frac{\psi(x)}{1+|x|^2}
\int_Z\rho^2(z)\lambda(dz).
\end{aligned}
\end{equation*}
The remaining local estimates follow as in
Lemma 3.8 of \cite{barlesBackwardStochasticDifferential1997}. Since
\[
-\frac{\partial\chi}{\partial t}(t,x)
=
C_1\psi(x)\chi(t,x),
\]
choosing $C_1$ sufficiently large gives
\begin{equation}\label{chi>}
    \begin{aligned}
-&\frac{\partial\chi}{\partial t}(t,x)
>{}
\sup_{u\in U}
\left[
\left\langle D\chi(t,x),b(t,x,u)\right\rangle
+
\frac12\operatorname{Tr}
\left(
\sigma\sigma^\top(t,x,u)D^2\chi(t,x)
\right)
\right]\\
&+
\int_Z\sup_{u\in U}
\Big[
\chi\bigl(t,x+c(t,x,u,z)\bigr)-\chi(t,x)-\left\langle D\chi(t,x),c(t,x,u,z)\right\rangle
\Big]\lambda(dz)
\end{aligned}
\end{equation}
on $[t_1,T]\times\mathbb R^n$, where $t_1=T-\frac{A}{C_1}$.

If there are two viscosity solutions $V,U$, then let $w=V-U$. By assumptions, we have
\begin{equation*}
        \lim_{|x|\to \infty}|w(t,x)|e^{-A\ln^2{|x|}}=0
    \end{equation*}
uniformly for $t\in [0,T]$ for some $A$. Hence $|w|-\alpha\chi$ is bounded from above in $[t_1,T]\times\mathbb{R}^n$ for any $\alpha>0$. Let
\begin{equation*}
    M=\max_{(t,x)\in[t_1,T]\times\mathbb{R}^n}(|w|-\alpha\chi)(t,x)=(|w|-\alpha\chi)(t_0,x_0),
\end{equation*}
where $(t_0,x_0)$ is the point achieving the maximum. If $|w|(t_0,x_0)=0$, then
\begin{equation*}
    (|w|-\alpha\chi)(t,x)\le 0.
\end{equation*}
Now we treat the case $w(t_0,x_0)>0$. The case for $w(t_0,x_0)<0$ is treated in a similar way. Since
\begin{equation*}
    w(t,x)-\alpha\chi(t,x)\le (|w|-\alpha\chi)(t,x)\le w(t_0,x_0)-\alpha\chi(t_0,x_0), 
\end{equation*}
$w-\alpha\chi$ attains a global maximum at $(t_0,x_0)$. Since $w$ is a viscosity subsolution of (\ref{hjb0}) by Lemma \ref{l6}, if $t_0\in[t_1,T)$, we will have
\begin{equation}
\begin{aligned}
        &-\frac{\partial \chi}{\partial t}(t_0,x_0)\le\sup_{u\in U}\Bigg(\left\langle D\chi(t_0,x_0),b(t_0,x_0,u)\right\rangle+{\frac{1}{2}}\text{Tr}(\sigma\sigma^{\top}(t_0,x_0,u)D^2\chi(t_0,x_0))\Bigg)
        \\&+\int_{Z}\sup_{u\in U}\Big(\chi(t_0,x_0+c(t_0,x_0,u,z))-\chi(t_0,x_0)-\langle D\chi(t_0,x_0), c(t_0,x_0,u,z)\rangle\Big)\lambda(dz) 
\end{aligned}
\end{equation}
which contradicts (\ref{chi>}). Hence $t_0=T$. Noticing that $w(T,x)=0$, we have 
\begin{equation*}
    (|w|-\alpha\chi)(t,x)\le (|w|-\alpha\chi)(T,x_0)\le 0.
\end{equation*}
We obtain $|w|=0$ by letting $\alpha\to0$ in $[t_1,T]\times\mathbb{R}^n$. Then treat $t_1$ as the terminal time, by letting $t_2=(t_1-\frac{A}{C_1})^+$, we can obtain $|w|=0$ on $[t_2,t_1]\times \mathbb{R}^n$. Finally, we have
 $|w|=0$ on $[0,T]\times \mathbb{R}^n$.
\end{proof}

\appendix
\section{The time shift property}
For fixed $t$, let $\phi :[t,T]\times Z\to[0,T-t]\times Z, \phi(s,z)=(s-t,z)$. Then we define a random measure $N^t$ on $[0,T-t]\times Z$ by 
\begin{equation}
    N^t(A):=N(\phi^{-1}(A)), A\in \mathcal{B}([0,T-t])\otimes\mathcal{Z}.
\end{equation}
Clearly, $N^t$ is a Poisson random measure with mean measure $\text{Leb}\times \lambda$. Let $\tilde{N}^t(A):=N^t(A)-(\text{Leb}\times\lambda)(A)$ when $A\in \mathcal{B}([0,T-t])\otimes\mathcal{Z}$, and $(\text{Leb}\times\lambda)(A)<\infty$. For a stochastic process $H_s$, we set $\bar{H}_s=H_{t+s}$.
\begin{lemma}\label{tsp}
Suppose $H:[t,T]\times\Omega\times Z\to\mathbb{R}^n$ is $\mathcal{G}\otimes\mathcal{Z}$ measurable and
\[
\mathbb{E}\left[\int_t^T\int_Z |H(r,z)|^2N(dr,dz)\right]<\infty.
\]
Then
\begin{equation*}
    \int_t^{t+s}\int_{Z}H(r,z)\tilde{N}(dr,dz)=\int_0^s\int_Z\bar{H}(r,z)\tilde{N}^t(dr,dz), 0<s\le T-t.
\end{equation*}
where the first integral is under the filtration $\{\mathcal{F}_s\}_{0\le s\le T}$, and the second integral is under the filtration $\bar{\mathcal{F}}_s:=\mathcal{F}_{t+s},0\le s\le T-t.$
\end{lemma}

\begin{proof}
Let $L_s:=\int_t^{s}\int_{Z}H(r,z)\tilde{N}(dr,dz)$, then 
\begin{equation*}
    \mathbb{E}[\bar{L}_s\mid \bar{\mathcal{F}}_{s_0}]=\mathbb{E}\left[\int_t^{t+s}\int_{Z}H(r,z)\tilde{N}(dr,dz)\mid\mathcal{F}_{t+s_0}\right]=\bar{L}_{s_0},
\end{equation*}
hence $\bar{L}_s-L_t=\bar{L}_s-\bar{L}_0$ is an $\bar{\mathcal{F}}_s$-martingale. 

  For any bounded $\bar{\mathcal{F}}_s$-martingale $M$ with $M_0=0$, define $v_s:=\mathbb{E}[M_{T-t}\mid\mathcal{F}_s]$. Then for $s\ge t$, we have 
  $v_s=\mathbb{E}[M_{T-t}\mid\bar{\mathcal{F}}_{s-t}]=M_{s-t}$; for $s\le t$, we have $v_s=\mathbb{E}[M_0\mid\mathcal{F}_s]=0$. Therefore, $\bar{v}_s=M_s$ and $v$ stopped at $t$ is identically $0$.

  Then the bracket of $\bar{L}-\bar{L}_0$ and $M$ under filtration $\bar{\mathcal{F}}_s$ is 
 \begin{equation*}
 \begin{aligned}
     {}[\bar{L}-\bar{L}_0,M]^{\bar{\mathcal{F}}}_s
     &=[\bar{L},M]^{\bar{\mathcal{F}}}_s=[\bar{L},\bar{v}]_s \\
     &=[L,v]^{\mathcal{F}}_{t+s}-[L,v]^{\mathcal{F}}_t+L_tv_t
       =[L,v]^{\mathcal{F}}_{t+s}\\
     &=\sum_{r\le t+s}\int_{Z}H(r,z)\Delta v_rN(\{r\}\times dz)\\
     &=\int_t^{t+s}\int_{Z}H(r,z)\Delta v_rN(dr\times dz)\\
     &=\int_0^{s}\int_{Z}\bar{H}(r,z)\Delta M_rN^t(dr\times dz)\\
     &=\left[\int_0^s\int_Z\bar{H}(r,z)\tilde{N}^t(dr,dz),M\right]^{\bar{\mathcal{F}}}_s.
     \end{aligned}
 \end{equation*}
 Since it holds for any bounded martingale $M$, we can obtain $$\bar{L}_s-\bar{L}_0=\int_0^s\int_Z\bar{H}(r,z)\tilde{N}^t(dr,dz).$$ 
\end{proof}
By the result of Lemma \ref{tsp}, we obtain
\begin{lemma}\label{det}
    Suppose $H:[t,T]\times\Omega\times Z\to\mathbb{R}^n$ is $\mathcal{G}^t\otimes\mathcal{Z}$ measurable and
    \[
    \mathbb{E}\left[\int_t^T\int_Z |H(r,z)|^2N(dr,dz)\right]<\infty,
    \]
    where $\mathcal{G}^t$ is the progressive $\sigma$-algebra under filtration $\mathcal{F}^t_s$. Then
    \[
    \int_t^{t+s}\int_Z H(r,z)\tilde{N}(dr,dz)
    \]
    is adapted to $\{\mathcal{F}^t_{t+s}\}_{0\le s\le T-t}$.
\end{lemma}
\section{The directedness property}
\begin{lemma}\label{dir}
    Under Assumption \ref{ass1} and Assumption \ref{ass2}, for any $u^1,u^2\in\mathcal{U}^{t,T}$, there is a $u^3\in\mathcal{U}^{t,T}$ such that $J(t,x,u^1)\vee J(t,x,u^2)= J(t,x,u^3)$ a.s.
\end{lemma}
\begin{proof}
Let $A=\{J(t,x,u^1)\ge J(t,x,u^2)\}\in\mathcal{F}_t$. We set $u^3=u^1I_A+u^2I_{A^c}$. Clearly, $u^3\in\mathcal{U}^{t,T}$.
Since for any $A\in\mathcal{F}_t$, any progressive process $h$, any $s\ge t$, we always have 
\begin{equation*}
    I_A\int_t^s\int_Zh(r,\omega,z)\tilde{N}(dr,dz)=\int_t^s\int_ZI_Ah(r,\omega,z)\tilde{N}(dr,dz).
\end{equation*}
We can obtain the equation that $I_AX^{t,x,u^1}_s+I_{A^c}X^{t,x,u^2}_s$ satisfies,
\begin{equation*}
\begin{aligned}
    I_AX^{t,x,u^1}_s&+I_{A^c}X^{t,x,u^2}_s=x+\int_t^s b(r,I_AX^{t,x,u^1}_r+I_{A^c}X^{t,x,u^2}_r,I_Au^1_r+I_{A^c}u^2_r)dr\\&+\int_t^s\sigma(r,I_AX^{t,x,u^1}_r+I_{A^c}X^{t,x,u^2}_r,I_Au^1_r+I_{A^c}u^2_r)dB_r\\&+\int_t^s\int_Zc(r,I_AX^{t,x,u^1}_{r-}+I_{A^c}X^{t,x,u^2}_{r-},I_Au^1_r+I_{A^c}u^2_r,z)\tilde{N}(dr,dz). 
\end{aligned}  
\end{equation*}
By the uniqueness of the solution of (\ref{system}), we know $X^{t,x,u^3}_s=I_AX^{t,x,u^1}_s+I_{A^c}X^{t,x,u^2}_s$. Then we have 
\begin{equation*}
    J(t,x,u^3)=I_AJ(t,x,u^1)+I_{A^c}J(t,x,u^2)=J(t,x,u^1)\vee J(t,x,u^2)
\end{equation*}
\end{proof}

\end{document}